\documentclass[10pt,a4paper]{article}
\usepackage[T1]{fontenc}
\usepackage[utf8]{inputenc}
\usepackage{amsmath,amsthm,amsfonts,amssymb,mathtools}
\usepackage{booktabs}
\usepackage{tikz}
\usetikzlibrary{calc}
\colorlet{figedge}{black}          
\colorlet{figboundary}{black!70}   
\definecolor{figchanged}{RGB}{190,50,20}  
\colorlet{figregion}{black!9}      
\definecolor{figsecond}{RGB}{30,80,170}  
\colorlet{figbranch}{black!8}       

\usepackage[hidelinks,hypertexnames=false,hyperfootnotes=false]{hyperref}
\usepackage{cleveref}
\usepackage{microtype}
\usepackage{enumitem}
\setlist[enumerate]{beginpenalty=10000}
\hypersetup{pdftitle={Generalised Ptolemy groups, Hecke groups and the Brown-Thompson groups T(p-1,2)},pdfauthor={Tamara Kohler and Deniz E. Stiegemann}}

\theoremstyle{plain}
\newtheorem{thm}{Theorem}[section]
\newtheorem{lem}[thm]{Lemma}
\newtheorem{prop}[thm]{Proposition}
\newtheorem{cor}[thm]{Corollary}
\theoremstyle{definition}
\newtheorem{defn}[thm]{Definition}
\newtheorem{rem}[thm]{Remark}
\AddToHook{env/lem/begin}{\crefalias{thm}{lem}}
\AddToHook{env/prop/begin}{\crefalias{thm}{prop}}
\AddToHook{env/cor/begin}{\crefalias{thm}{cor}}
\AddToHook{env/defn/begin}{\crefalias{thm}{defn}}
\AddToHook{env/rem/begin}{\crefalias{thm}{rem}}
\newtheorem*{thmA}{Theorem A}
\newtheorem*{thmB}{Theorem B}
\newtheorem*{corC}{Corollary}
\crefname{thm}{Theorem}{Theorems}
\crefname{lem}{Lemma}{Lemmas}
\crefname{prop}{Proposition}{Propositions}
\crefname{cor}{Corollary}{Corollaries}
\crefname{defn}{Definition}{Definitions}
\crefname{rem}{Remark}{Remarks}
\crefname{section}{Section}{Sections}
\crefname{subsection}{Section}{Sections}
\crefname{figure}{Figure}{Figures}
\newcommand{\disk}{\mathbb D}

\newcommand{\sircle}{\mathbb S^1}
\newcommand{\Pt}{\mathit{Pt}}
\newcommand{\PHecke}{\mathrm{P}\mkern-1.5mu H}
\newcommand{\Homeo}{\operatorname{Homeo}_+}
\newcommand{\Z}{\mathbb Z}
\newcommand{\R}{\mathbb R}
\newcommand{\defemph}[1]{\emph{#1}}
\title{Generalised Ptolemy groups, Hecke groups and the Brown--Thompson groups $T_{p-1,2}$}
\author{Tamara Kohler\thanks{University of Amsterdam. E-mail: \texttt{t.x.j.kohler@uva.nl}}
\and Deniz E. Stiegemann\thanks{E-mail: \texttt{deniz@stiegemann.com}}}
\date{}

\begin{document}
\maketitle
{\renewcommand{\thefootnote}{}%
\footnotetext{\textit{Acknowledgements.} We thank Tobias Osborne and Toby Cubitt for helpful discussions, and Ayberk Zeytin for sending us a summary of his results. This work was partially supported by the National Science Foundation under award Nos.~2016245 and 2440805, and the Australian Research Council Centre of Excellence for Engineered Quantum Systems (EQUS, CE170100009).}%
\footnotetext{\textit{MSC2020:} Primary 20F65; Secondary 20H10, 57K20.}}

\begin{abstract}
Penner's universal Ptolemy group acts by flips on ideal triangulations of the hyperbolic plane with a marked oriented edge, and it is isomorphic to Thompson's group $T$. For every $p\geq3$, we define flips of ideal $p$\nobreakdash-gonal tessellations that carry the marking along, and the group of orientation-preserving circle homeomorphisms that take a fixed marked tessellation to one reachable from it by flips. We prove that this group is conjugate to the Brown--Thompson group $T_{p-1,2}$ (Theorem A), and that for the regular tessellation it is the group of homeomorphisms of $\R\cup\{\infty\}$ that are piecewise in the Hecke group $H_p$, with breakpoints in the orbit of $\infty$ (Theorem B). This gives a piecewise-projective model of $T_{n,2}$ for every $n\geq2$; on $[0,\infty]$, the conjugating map is, after a change of variable, Panti's generalisation of Minkowski's question-mark function.
\end{abstract}

\section{Introduction}\label{sec:intro}

Penner's universal Ptolemy group is generated by the elementary moves of ideal triangulations of the hyperbolic plane with a marked oriented edge: a move replaces the common edge of two triangles with the other diagonal of the quadrilateral they form \cite[\S2]{penner}. Acting on the boundary circle, it is Thompson's group $T$ of piecewise-linear homeomorphisms of $\R/\Z$ that preserve the dyadic rationals, with dyadic breakpoints and slopes in $2^{\Z}$ \cite[\S5]{cannon:1996}. Kontsevich observed this, and Imbert proved it \cite[\S0 and Théorème~2.3]{Imbert:1997}, by identifying the Ptolemy group with the group $\mathrm{PPSL}(2,\Z)$ of piecewise-$\mathrm{PSL}_2(\Z)$ homeomorphisms of $\R\cup\{\infty\}$ (see also \cite[Theorem~3]{penner}), which is isomorphic to $T$ \cite[Théorème~1.1]{Imbert:1997}, \cite[Theorem~7.3]{cannon:1996}.

The moves act inside the disc and $T$ acts on its boundary. Osborne and Stiegemann used this discrete bulk--boundary correspondence to introduce dynamics for holographic codes \cite{Osborne_2020}. For other tessellations with a tree-like structure, they asked for the analogue of Thompson's group, and suggested starting from a generalisation of the Ptolemy group \cite[\S7]{Osborne_2020}. We answer this question for tessellations by ideal $p$-gons, for every $p\geq3$.

\paragraph{Flips and the group.} Let $p\geq3$ and $n=p-1$. A \emph{tessellation} is a locally finite set of disjoint geodesics of the hyperbolic disc whose complementary regions, its faces, are ideal $p$-gons; a \emph{marked} tessellation $\tau'=(\tau,e)$ is a tessellation $\tau$ with one edge $e$ marked and oriented. Two faces with a common edge $d$ form an ideal $2n$-gon with vertices $v_0,\dots,v_{2n-1}$ in anticlockwise order, where $d=\{v_0,v_n\}$. The \emph{flip} at $d$ replaces $d$ with $\{v_1,v_{n+1}\}$, and moves the marking with it if $d$ is marked (\cref{def:flip}); for $p=3$ it is Penner's move. A marked tessellation is \emph{reachable} from another if finitely many flips take the one to the other. An orientation-preserving homeomorphism $f$ of the circle acts on marked tessellations by moving the endpoints of the edges, and the \emph{generalised Ptolemy group} of a marked tessellation $\tau'_*$, the reference, is
\[
    \Pt_p(\tau'_*)=\{f\in\Homeo(\sircle): f\cdot\tau'_*\text{ is reachable from }\tau'_*\}.
\]
Different references give conjugate groups (\cref{prop:subgroup}); we write $\Pt_p$ for the abstract group. For $p=3$ it is Penner's group (\cref{rem:penner}).

\paragraph{Results.} The \emph{Brown--Thompson group} $T_{n,2}$ \cite[\S4A]{brown_1987} consists of the orientation-preserving piecewise-linear homeomorphisms of $\R/2\Z$ with finitely many breakpoints, all in $\Z[1/n]/2\Z$, with slopes in $n^{\Z}$ and preserving $\Z[1/n]/2\Z$. Writing the points of the circle as $e^{\pi\mathrm ix}$, $x\in\R/2\Z$, the \emph{cyclotomic tessellation} $\tau'_{\mathrm{cyc}}$ consists of the geodesics joining $e^{\pi\mathrm i a}$ and $e^{\pi\mathrm i b}$ for $[a,b]=[jn^{-k},(j+1)n^{-k}]$, $k\geq0$, marked from $1$ to $-1$ (\cref{def:cyclotomic}).

\begin{thmA}[\cref{thm:main}]
$\Pt_p(\tau'_{\mathrm{cyc}})=T_{p-1,2}$. For every marked tessellation $\tau'_*$, the homeomorphism that carries $\tau'_*$ to $\tau'_{\mathrm{cyc}}$ conjugates $\Pt_p(\tau'_*)$ onto $T_{p-1,2}$. In particular, $\Pt_p\cong T_{p-1,2}$.
\end{thmA}

In the upper half-plane, whose boundary $\R\cup\{\infty\}$ we identify with $\sircle$ by the Cayley transform (\cref{sec:hecke}), let $H_p$ be the Hecke group generated by $S(z)=-1/z$ and $U(z)=z+\lambda_p$, where $\lambda_p=2\cos(\pi/p)$. The \emph{regular tessellation} $\tau'_{\mathrm{reg}}$ consists of the $H_p$-images of the geodesic from $0$ to $\infty$, marked from $0$ to $\infty$, and its vertices form the orbit $X_p=H_p\cdot\infty$. Let $\PHecke_p$ be the group of homeomorphisms of $\R\cup\{\infty\}$ that agree with elements of $H_p$ on the arcs of a finite partition with endpoints in $X_p$ (\cref{def:PH}).

\begin{thmB}[\cref{thm:hecke}]
$\Pt_p(\tau'_{\mathrm{reg}})=\PHecke_p$.
\end{thmB}

\begin{corC}[\cref{cor:hecke,prop:panti}]
The homeomorphism $q_p$ that carries $\tau'_{\mathrm{reg}}$ to $\tau'_{\mathrm{cyc}}$ conjugates $\PHecke_p$ onto $T_{p-1,2}$. On $[0,\infty]$, $q_p=M_p\circ L$, where $M_p$ is Panti's Minkowski function and ${L(x)=x/(\lambda_px+1)}$; and ${q_p(-1/x)=q_p(x)+1}$ for all~$x$.
\end{corC}

For $p=3$, $\lambda_3=1$, $H_3=\mathrm{PSL}_2(\Z)$, $\tau_{\mathrm{reg}}$ is the Farey tessellation, $\tau_{\mathrm{cyc}}$ is Penner's dyadic tessellation, $x\mapsto x/2$ conjugates $T_{2,2}$ to $T$, and $M_3$ is Minkowski's question-mark function: Theorems A and B and the first statement of the Corollary are the results recalled above (Sections~\ref{sec:theorem-a} and~\ref{sec:hecke}). For $p=4$, $5$ and $6$, $\lambda_p$ is $\sqrt2$, the golden ratio and $\sqrt3$, and $\Pt_p$ is $T_{3,2}$, $T_{4,2}$ and $T_{5,2}$.

The subscripts of $T_{p-1,2}$ come from the dual tree of a tessellation, which has a vertex for each face and an edge for each edge, and is $p$-regular (\cref{lem:tree-density}). Cutting it at the marked edge leaves two rooted trees, in which every face has $n=p-1$ children; correspondingly, the elements of $T_{n,2}$ are affine on the intervals of some repeated $n$-fold subdivision of $[0,1]$ and $[1,2]$.

\paragraph{Relation to previous work.} Genevois, Lonjou and Urech identify all of Brown's groups $T_{n,r}$ with images of asymptotically rigid mapping class groups of thickened trees; for $T=T_{2,1}$ they refer to the description of $T$ as a mapping class group of a surface by Funar, Kapoudjian and Sergiescu \cite[\S2.3]{FKS2012}, and say that the general case follows similarly \cite[\S2, p.~7]{GLU2022}. For $p=3$, Funar, Kapoudjian and Sergiescu also sketch, through dual trees, why the Ptolemy group is anti-isomorphic to $T$ \cite[\S3.2, Theorem~3.2]{FKS2012}, and Zeytin gives an algorithm that writes every element of $T$ as a product of homeomorphisms, each of which flips one edge of the Farey tessellation \cite[Theorem~4.5, Lemma~5.3 and Theorem~5.5]{zeytin-boundary}. Theorem A gives a complete proof through explicit flips for every $p$. Its main step is that flips inside a polygon can move the marking to any diagonal, with either orientation (\cref{lem:marked}); Morigi proves the corresponding connectivity for unmarked flips of $p$-angulations of a polygon \cite[Lemma~4.7 and Proposition~3.6]{morigi-2024}.

Theorem B gives a piecewise-projective model of $T_{n,2}$ for every $n\geq2$, as a group of piecewise-$H_{n+1}$ homeomorphisms in the sense of Greenberg \cite[\S1.1 and \S1.11]{greenberg-1992}. For even $n$, $x\mapsto2x$ conjugates Brown's group $T_{n,1}$, acting on $\R/\Z$, onto $T_{n,2}$, since $2$ is a unit of $\Z[1/n]$; for odd $n$, the two groups are not isomorphic, by Liousse \cite[Consequence~7]{liousse-2008} (her $T_{r,m}$ is our $T_{m,r}$). Bashwinger and Zaremsky, who write $T_n$ for $T_{n,1}$, note that Thurston's model of $T$ by piecewise-$\mathrm{PSL}_2(\Z)$ homeomorphisms does not generalise to $T_n$ for $n>2$ \cite[p.~2]{bashwinger-zaremsky}; for even $n$, Theorem B gives a model of $T_n$ by piecewise-$H_{n+1}$ homeomorphisms. Panti's Minkowski function satisfies $M_p\circ B_j=C_j\circ M_p$ for elements $B_j$ of $H_p$ and the affine maps $C_j(x)=(x+j-1)/n$ \cite[Theorem~5.1]{PANTI202250}; the Corollary assembles these relations between maps into a conjugacy of groups.

Independently of us, Zeytin extends his results on $T$ \cite{zeytin-boundary} to all Hecke groups, in work in preparation \cite{zeytin-hecke}. The results that he has announced to us include counterparts of Theorems A and B and of the first statement of the Corollary. He also bounds the number of flips between two $p$-angulations, and extends his algorithm to $T_{p-1,2}$ and to the larger Higman--Thompson group $V_{p-1,2}$.

\paragraph{Idea of the proof.} An orientation-preserving homeomorphism of the circle that carries one marked tessellation to another is unique, and one exists for any two: it matches the faces beside the marked edges, then their children, and so on along the dual trees (\cref{prop:characteristic}). So $\Pt_p(\tau'_*)$ corresponds to the set of marked tessellations reachable from $\tau'_*$ (\cref{sec:tess}). These are exactly the marked tessellations that agree with $\tau_*$ outside a polygon formed by finitely many faces, by the connectivity result above (\cref{cor:admissible}). So $f\in\Pt_p(\tau'_*)$ if and only if, outside such a polygon, $f$ maps each branch of faces onto a branch by the map that matches their faces in order, the branch map (\cref{prop:branch}); this is \cref{sec:flips}. The branch maps of $\tau_{\mathrm{cyc}}$ are affine, which gives Theorem A (\cref{sec:forests}), and those of $\tau_{\mathrm{reg}}$ are elements of $H_p$, which gives Theorem B (\cref{sec:hecke}). The Corollary follows by conjugating with the homeomorphism from $\tau'_{\mathrm{reg}}$ to $\tau'_{\mathrm{cyc}}$. \Cref{sec:conclusion} returns to the motivating question.

\section{Tessellations and the characteristic map}\label{sec:tess}

\Cref{sec:flips} changes tessellations of the Poincaré disc $\disk$ by ideal $p$-gons through local moves, whereas $T_{n,2}$ acts on the circle $\sircle$. To link the two, we show that orientation-preserving homeomorphisms of $\sircle$ act simply transitively on marked tessellations, through the endpoints of edges (\cref{prop:characteristic}); the homeomorphism that carries one marked tessellation to another is what we call, following Penner, the characteristic map, and the later sections use how it is built: faces are matched outwards from the marked edge, which works because they form a tree and the vertices are dense.

\subsection{Tessellations}\label{sec:tessellations}

Throughout, $p\geq3$ and $n=p-1$. We write $\{a,b\}$ for the geodesic of $\disk$ with endpoints $a\neq b$ in $\sircle$. The closure of each of the two open half-planes it bounds meets $\sircle$ in one of the closed arcs between $a$ and $b$; we say that the half-plane lies \defemph{over} that arc, and so does the geodesic. For points $v_1,\dots,v_m\in\sircle$, $m\geq3$, in anticlockwise order, the \defemph{ideal polygon} $P$ with these \defemph{vertices}, $V(P)=\{v_1,\dots,v_m\}$, is the convex region bounded by the \defemph{sides} $\{v_i,v_{i+1}\}$ (indices modulo $m$). Its complement in $\disk$ is the disjoint union of its sides and of the half-planes over the anticlockwise arcs from $v_i$ to $v_{i+1}$, the \defemph{arcs} of the sides. Two geodesics with four distinct endpoints meet if and only if their endpoints interleave on $\sircle$ (the \defemph{linking fact}). The geodesic and the half-plane over an arc of length $2\theta<\pi$ have Euclidean distance $\sec\theta-\tan\theta$ from the origin, which decreases from $1$ to $0$ as $\theta$ goes from $0$ to $\pi/2$ (the \defemph{size fact}).

\begin{defn}\label{def:tessellation}
A \defemph{tessellation} is a set $\tau$ of pairwise disjoint geodesics, its \defemph{edges}, such that every compact subset of $\disk$ meets only finitely many edges (\defemph{local finiteness}) and every component of $\disk\setminus\bigcup\tau$ is an ideal $p$-gon. These components are the \defemph{faces} of $\tau$, and $V(\tau)\subset\sircle$ is the set of their vertices. A \defemph{marked tessellation} $\tau'=(\tau,e)$ consists of a tessellation $\tau$ and an edge $e$ of $\tau$ with one endpoint chosen as its \defemph{initial point}, the other being its \defemph{terminal point}; $e$ is the \defemph{marked edge}, Penner's distinguished oriented edge \cite[\S1]{penner}.
\end{defn}

Tessellations exist for every $p$: \cref{sec:hecke} recalls the regular one, and \cref{sec:forests} obtains the cyclotomic one from it. By local finiteness, $\bigcup\tau$ is closed and a small disc about a point of an edge meets no other edge. Hence each side of a face is an edge, and each edge $s$ is a side of exactly two faces, one in each half-plane bounded by $s$. The \defemph{dual graph} has a vertex for each face and, for each edge $s$, an edge joining the two faces with side $s$, the \defemph{dual edge} of $s$. A set of faces is \defemph{connected} if any two of its faces are joined by a path in the dual graph through faces of the set. A \defemph{polygon} of $\tau$ is an ideal polygon whose sides are edges of $\tau$, and a \defemph{$p$-angulation} of an ideal polygon is a set of pairwise disjoint diagonals that cut it into ideal $p$-gons, its faces.

\begin{lem}\label{lem:tree-density}
Let $\tau$ be a tessellation.
\begin{enumerate}[font=\normalfont]
\item[(a)] The dual graph of $\tau$ is a $p$-regular tree, and for each edge $s$ the faces on either side of $s$ form a subtree.
\item[(b)] The vertex set $V(\tau)$ is dense in $\sircle$.
\item[(c)] Let $\mathcal F$ be a finite connected set of $k\geq1$ faces. The union $P$ of these faces and of the edges shared by two of them is a polygon of $\tau$ with $2+k(p-2)$ vertices. Its sides are the sides of faces in $\mathcal F$ that are not shared by two faces in $\mathcal F$, and the shared edges form a $p$-angulation of $P$ with faces $\mathcal F$. Conversely, every polygon of $\tau$ is formed in this way by the finitely many faces inside it, which form a connected set.
\end{enumerate}
\end{lem}

\begin{proof}
(a) A geodesic segment joining points of two faces crosses finitely many edges (local finiteness), each once, passing from one face with that side to the other; so the faces along it form a path. Faces on different sides of an edge $s$ share no side other than $s$, so the dual edge of $s$ is the only dual edge between faces on the two sides of $s$, and removing it disconnects the dual graph: it is a bridge. An edge on a cycle is never a bridge, so there are no cycles; in particular each face has $p$ distinct neighbours. The faces on one side of $s$ form a connected set, by the first step, as half-planes are convex; so they form a subtree.

(b) If an open arc $I$ contains no vertex, let $H$ be the half-plane over a closed arc $J\subset I$ of positive length. Edges end in $V(\tau)$, outside $I$; so no edge meets the geodesic bounding $H$ (linking fact) or lies in $H$. Thus the convex, hence connected, set $H$ lies in one face, an ideal $p$-gon, whose closure meets $\sircle$ only in its $p$ vertices, not in the arc $J$.

(c) We induct on $k$. For $k\geq2$, let $F$ be a leaf of the subtree spanned by $\mathcal F$, $G$ its neighbour in $\mathcal F$ and $s$ their common side. By induction, $\mathcal F\setminus\{F\}$ forms a polygon $P_0$ as stated; $s$ is one of its sides, since $G$ is the only face of $\mathcal F\setminus\{F\}$ with side $s$. The connected set $P_0$ lies in the half-plane bounded by $s$ that contains $G$, and $F$ in the other. So $P_0\cup s\cup F$ is the ideal polygon with the vertices of $P_0$ and the $p-2$ others of $F$, and with the sides of $P_0$ and $F$ other than $s$.

Conversely, let $P$ be a polygon of $\tau$. A face meets no side of $P$, so it lies in $P$ or outside it; those in $P$ have their vertices among those of $P$, so there are finitely many. An edge meeting $P$ lies in $P$ and is a side of two of them, and conversely, as a side of $P$ has a face outside $P$; so $P$ is the union of these faces and of the edges between them. They form a connected set: as $P$ is convex, the faces along a geodesic segment joining two of them, which form a path as in (a), lie in $P$.
\end{proof}

\begin{figure}[tbp]
\centering
\begin{tikzpicture}[x=1.75cm, y=1.75cm]
    \fill[figbranch] (0:1) arc[start angle=0, end angle=180, radius=1] -- cycle;
    \draw[figboundary, line width=0.4pt] (0,0) circle[radius=1];
    \draw[figedge, line width=0.35pt] (0:1) arc[start angle=-90, end angle=-250, radius=0.1763];
    \draw[figedge, line width=0.35pt] (20:1) arc[start angle=-70, end angle=-230, radius=0.1763];
    \draw[figedge, line width=0.35pt] (40:1) arc[start angle=-50, end angle=-210, radius=0.1763];
    \draw[figedge, line width=0.35pt] (60:1) arc[start angle=-30, end angle=-190, radius=0.1763];
    \draw[figedge, line width=0.35pt] (80:1) arc[start angle=-10, end angle=-170, radius=0.1763];
    \draw[figedge, line width=0.35pt] (100:1) arc[start angle=10, end angle=-150, radius=0.1763];
    \draw[figedge, line width=0.35pt] (120:1) arc[start angle=30, end angle=-130, radius=0.1763];
    \draw[figedge, line width=0.35pt] (140:1) arc[start angle=50, end angle=-110, radius=0.1763];
    \draw[figedge, line width=0.35pt] (160:1) arc[start angle=70, end angle=-90, radius=0.1763];
    \draw[figedge, line width=0.6pt] (0:1) arc[start angle=-90, end angle=-210, radius=0.5774];
    \draw[figedge, line width=0.6pt] (60:1) arc[start angle=-30, end angle=-150, radius=0.5774];
    \draw[figedge, line width=0.6pt] (120:1) arc[start angle=30, end angle=-90, radius=0.5774];
    \draw[figedge, line width=0.9pt] (0:1) -- (180:1);
    \draw[figedge, line width=0.4pt] (1.6:1.07) arc[start angle=1.6, end angle=52, radius=1.07];
    \draw[figedge, line width=0.4pt] (1.6:1.04) -- (1.6:1.1);
    \draw[figedge, line width=0.4pt] (52:1.04) -- (52:1.1);
    \node[font=\small, inner sep=0pt] at (1.0132,0.585) {$I_1$};
    \draw[figedge, line width=0.4pt] (68:1.07) arc[start angle=68, end angle=112, radius=1.07];
    \draw[figedge, line width=0.4pt] (68:1.04) -- (68:1.1);
    \draw[figedge, line width=0.4pt] (112:1.04) -- (112:1.1);
    \node[font=\small, inner sep=0pt] at (0,1.17) {$I_2$};
    \draw[figedge, line width=0.4pt] (128:1.07) arc[start angle=128, end angle=178.4, radius=1.07];
    \draw[figedge, line width=0.4pt] (128:1.04) -- (128:1.1);
    \draw[figedge, line width=0.4pt] (178.4:1.04) -- (178.4:1.1);
    \node[font=\small, inner sep=0pt] at (-1.0132,0.585) {$I_3$};
    \draw[figedge, line width=0.4pt] (0.8:1.33) arc[start angle=0.8, end angle=179.2, radius=1.33];
    \draw[figedge, line width=0.4pt] (0.8:1.3) -- (0.8:1.36);
    \draw[figedge, line width=0.4pt] (179.2:1.3) -- (179.2:1.36);
    \node[font=\small, inner sep=0pt, anchor=west] at (1.1679,0.7448) {$I$};
    \node[font=\scriptsize, inner sep=0pt] at (1.07,-0.09) {$0$};
    \node[font=\scriptsize, inner sep=0pt] at (60:1.135) {$1/3$};
    \node[font=\scriptsize, inner sep=0pt] at (120:1.135) {$2/3$};
    \node[font=\scriptsize, inner sep=0pt] at (-1.07,-0.09) {$1$};
    \node[font=\small, inner sep=0pt, anchor=north] at (0,-0.06) {$s$};
    \node[font=\small, inner sep=0pt] at (0,0.19) {$F$};
    \node[font=\small, inner sep=0pt] at (0.4047,0.2337) {$s_1$};
    \node[font=\small, inner sep=0pt] at (0,0.4674) {$s_2$};
    \node[font=\small, inner sep=0pt] at (-0.4047,0.2337) {$s_3$};
\end{tikzpicture}
\caption{Example, $p=4$: in the cyclotomic tessellation (\cref{sec:cyclotomic}), writing $x$ for the point $e^{\pi\mathrm ix}$, the branch (shaded) beyond the edge $s=\{0,1\}$ on the side of the arc $I=[0,1]$. The vertices $0,1/3,2/3,1$ of the root $F$ cut $I$ into the arcs $I_1,I_2,I_3$ of the other sides $s_1,s_2,s_3$ of $F$. The children of $F$ are the faces beyond $s_1,s_2,s_3$; their other sides are drawn, deeper edges are not.}
\label{fig:branch}
\end{figure}
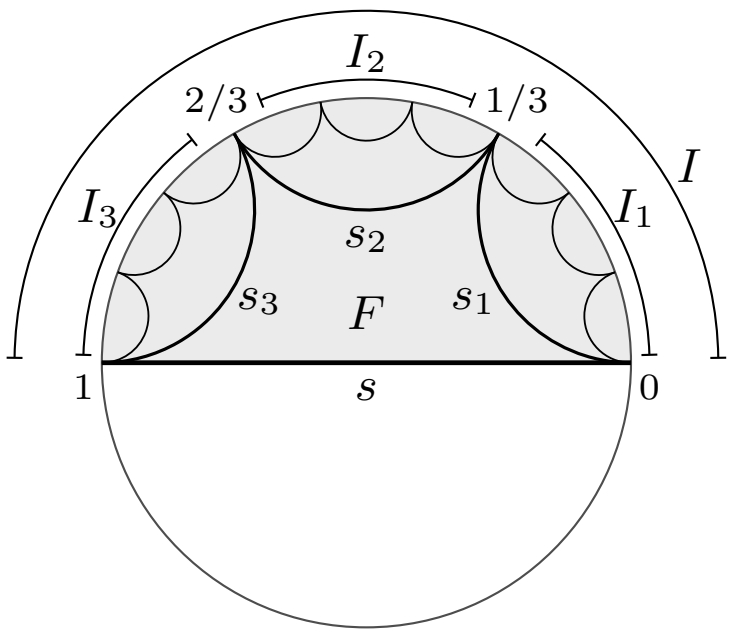

\paragraph{Branches.} Let $s$ be an edge and $I$ one of the two closed arcs between its endpoints. The \defemph{branch} beyond $s$ on the side of $I$ is the set of faces in the half-plane over $I$, equivalently of faces with all vertices in $I$; $I$ is its \defemph{arc}. By \cref{lem:tree-density}(a), it is a subtree of the dual tree. Its \defemph{root} is its face $F$ with side $s$. The vertices of $F$ cut $I$ into the arcs $I_1,\dots,I_n$ (anticlockwise) of the other sides $s_1,\dots,s_n$ of $F$. Every other face of the branch lies beyond one of these sides, so the branch consists of $F$ and the branches beyond $s_j$ on the side of $I_j$, $j=1,\dots,n$; their roots are the $n$ \defemph{children} of $F$ (\cref{fig:branch}). Thus a branch is a rooted tree in which every face has $n$ children, ordered along the arc, and every face lies in exactly one of the two branches beyond an edge.

\subsection{The action of circle homeomorphisms}\label{sec:action}

Circle homeomorphisms act on marked tessellations through the endpoints of edges; we show that this action preserves faces, dual trees and branches.
A map from a subset of $\sircle$ to $\sircle$ \defemph{preserves cyclic order} if it is injective and maps triples in anticlockwise order to triples in anticlockwise order; the homeomorphisms of $\sircle$ with this property are the orientation-preserving ones, and form the group $\Homeo(\sircle)$. For $f\in\Homeo(\sircle)$ put $f\cdot\{a,b\}=\{f(a),f(b)\}$, let $f\cdot F$ be the ideal polygon whose vertices are the images of those of an ideal polygon $F$, and put $f\cdot\tau=\{f\cdot s:s\in\tau\}$ and $f\cdot(\tau,e)=(f\cdot\tau,f\cdot e)$, where the initial point of $f\cdot e$ is the image of that of $e$.

\begin{lem}\label{lem:transport}
Let $\tau'=(\tau,e)$ be a marked tessellation and $h\in\Homeo(\sircle)$. Then $h\cdot\tau'$ is a marked tessellation with faces $h\cdot F$ for the faces $F$ of $\tau$. The map $F\mapsto h\cdot F$ is an isomorphism of dual trees that maps the branch beyond an edge $s$ on the side of an arc $I$ onto the branch beyond $h\cdot s$ on the side of $h(I)$.
\end{lem}

\begin{proof}
Incidences of finitely many geodesics depend only on the cyclic order of their endpoints, which $h$ preserves; density and the size fact handle the rest.

\emph{Disjointness.} Images of distinct edges are distinct ($h$ is injective) and disjoint: by the linking fact if the edges have four distinct endpoints, as $h$ preserves interleaving, and otherwise because they share an endpoint.

\emph{Finite pieces.} Let $P$ be formed by a finite connected set $\mathcal F$ of faces. Rerun the induction of \cref{lem:tree-density}(c) on images: $h\cdot F$ and $h\cdot P_0$ lie on opposite sides of $h\cdot s$, as the other vertices of $F$ and $P_0$ lie in different arcs between the endpoints of $s$. So the images of the shared edges cut $h\cdot P$ into the polygons $h\cdot F$, $F\in\mathcal F$. Any other edge is disjoint from $P$, so its endpoints lie in the arc of a side of $P$, and its image misses $h\cdot P$. So no image edge meets any $h\cdot F$.

\emph{Covering.} Let $P_j$ be formed by the faces at distance less than $j$ from a fixed face. As the vertices of $h\cdot P_j$ exhaust the dense set $h(V(\tau))$, for large $j$ (by compactness of $\sircle$) the sides of $h\cdot P_j$ lie over arcs so short that, by the size fact, they and the half-planes over their arcs miss a given point of $\disk$, so $h\cdot P_j$ contains it. So the complement of the image edges is the disjoint union of the open polygons $h\cdot F$, which are connected; these are its components.

\emph{Local finiteness.} By the size fact and uniform continuity of $h$, if $h\cdot s$ meets $\{|w|\leq r\}$, $r<1$, the endpoints of $h\cdot s$, hence those of $s$, are at least some $\delta>0$ apart, so $s$ meets a fixed compact disc, which only finitely many edges do.

\emph{Trees and branches.} The map $F\mapsto h\cdot F$ preserves which faces share a side, and maps the faces with vertices in $I$ to those with vertices in $h(I)$.
\end{proof}

\subsection{The characteristic map}\label{sec:characteristic}

\begin{figure}[tbp]
\centering
\input{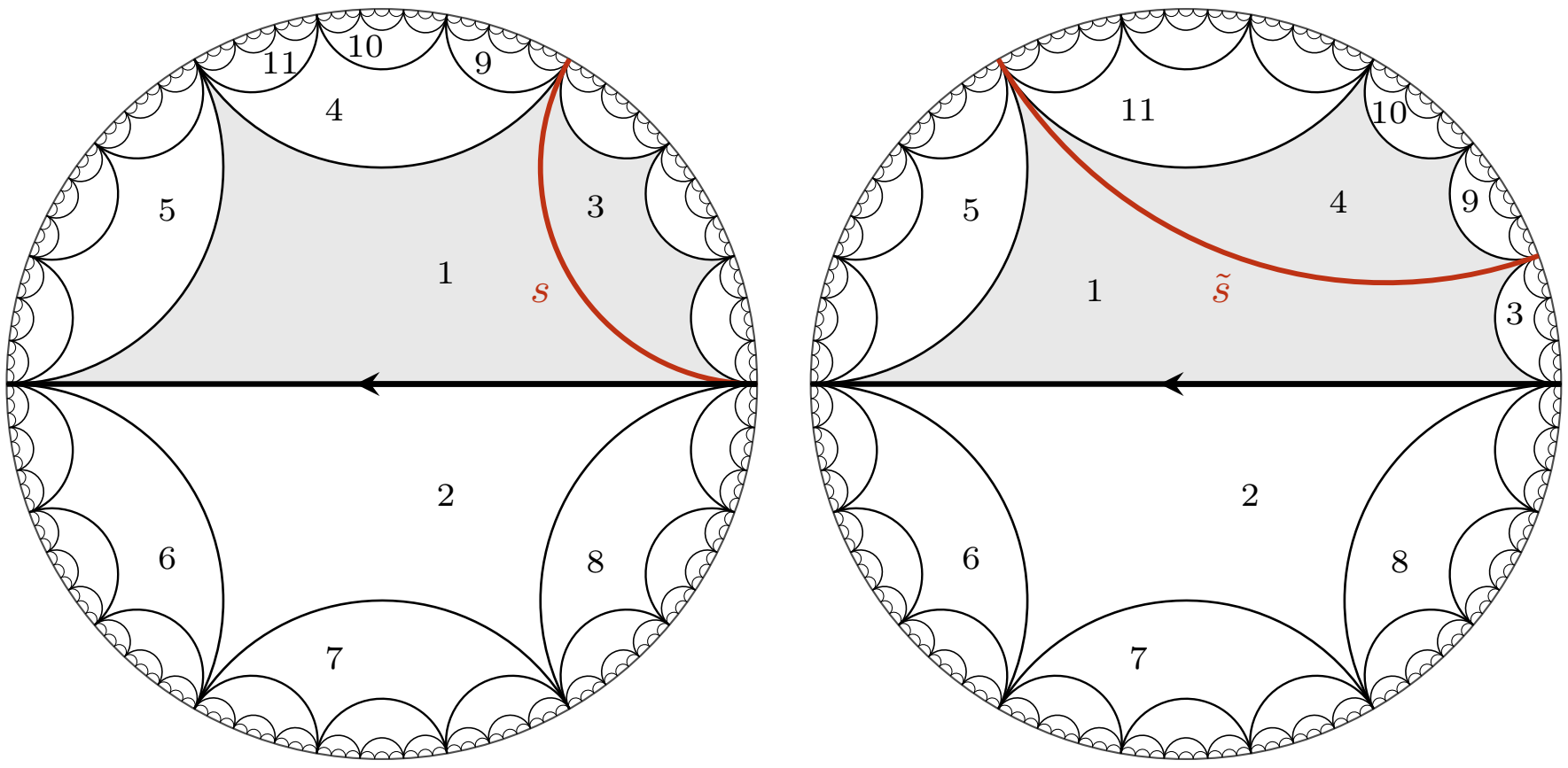}
\caption{Example, $p=4$: the characteristic map $h_{\tau'}$ of the marked tessellation $\tau'$ one flip away from $\tau'_*=\tau'_{\mathrm{cyc}}$ (\cref{sec:cyclotomic}). Left: $\tau'_*$. Right: $\tau'$, obtained by flipping the diagonal $s$ of the shaded hexagon to $\tilde s$ (\cref{sec:flips}). The arrow is the marked edge. Faces with the same number correspond under $h_{\tau'}$: the roots $1$ and $2$, their children $3$--$8$, and the children $9$--$11$ of face~$4$. Faces are matched by their position in the dual tree counted from the marked edge, not by their place in the disc, so $h_{\tau'}$ moves some faces outside the hexagon, where the tessellations agree: face~$4$ of $\tau_*$ is also a face of $\tau$, numbered~$11$ there. \Cref{fig:forest-pair} shows the same map as a forest pair. Geodesics are exact.}
\label{fig:characteristic}
\end{figure}

A homeomorphism carrying one marked tessellation to another must match the faces beside the marked edges, then their children, and so on. Let $\sigma'=(\sigma,d)$ and $\tau'=(\tau,e)$ be marked tessellations. \emph{Rule:} let $x,y$ be the endpoints of an edge $s$ of $\sigma$, matched with the endpoints $\hat x,\hat y$ of an edge $\hat s$ of $\tau$. The roots $F$ and $\hat F$ of the branches beyond $s$ and $\hat s$ on the sides of the anticlockwise arcs from $x$ to $y$ and from $\hat x$ to $\hat y$ have vertices $x=u_0,u_1,\dots,u_n=y$ and $\hat x=\hat u_0,\hat u_1,\dots,\hat u_n=\hat y$ in anticlockwise order. Match $F$ with $\hat F$ and $u_i$ with $\hat u_i$ (we say that $F$ \defemph{adds} $u_1,\dots,u_{n-1}$), and apply the rule to $u_{i-1},u_i$ and $\hat u_{i-1},\hat u_i$ for $i=1,\dots,n$. Match the initial and terminal points of $d$ with those of $e$, and apply the rule recursively, starting with $x,y$ the initial and terminal points of $d$, and again with $x,y$ its terminal and initial points. The \defemph{depth} of a face is its distance in the dual tree from the root of its branch beyond the marked edge. \Cref{fig:characteristic} shows an example.

\begin{lem}\label{lem:matching}
The matching is a bijection between the faces of $\sigma$ and of $\tau$, and it matches the vertices by a bijection $\varphi\colon V(\sigma)\to V(\tau)$ that preserves cyclic order and maps the vertices of each face onto those of the matched face.
\end{lem}

\begin{proof}
We induct on the depth of faces. The rule matches roots with roots and $i$th children with $i$th children, so by the description of branches it matches faces of each depth bijectively. The vertices that a face adds cut the arc of the branch it roots into the arcs of its children's branches, so they are interior to no deeper arc; as the arcs at each depth have disjoint interiors, a vertex is added by at most one face. Conversely, a vertex $v$ other than the endpoints of $d$ is added by a face $F$ of least depth with vertex $v$: the rule reaches $F$ through $d$ or a side of a face of smaller depth, neither of which ends at $v$. As this holds in $\sigma$ and $\tau$, $\varphi$ is bijective. For $j\geq1$, the faces of depth less than $j$ form polygons $P_j$ and $\hat P_j$ (\cref{lem:tree-density}(c)), and the vertices of $P_1$, those of the two roots, are matched in order. Passing to $j+1$ inserts the vertices added by each face of depth $j$ between the endpoints of its side towards the root, which are adjacent in $P_j$, and their partners in the same order into $\hat P_j$. So $\varphi$ preserves cyclic order on each $V(P_j)$, hence on $V(\sigma)$.
\end{proof}

\begin{lem}\label{lem:extension}
Let $A,B\subseteq\sircle$ be dense, and let $\varphi\colon A\to B$ be a bijection that preserves cyclic order. Then $\varphi$ has exactly one continuous extension $h\colon\sircle\to\sircle$, and $h\in\Homeo(\sircle)$.
\end{lem}

\begin{proof}
Two continuous extensions agree on the dense set $A$, hence everywhere. Cutting at $a_0\in A$ and at $\varphi(a_0)$, and parametrising anticlockwise by $[0,1)$, turns $\varphi$ into an increasing bijection $\tilde\varphi$ between dense subsets. Its extension $\tilde h(t)=\sup\{\tilde\varphi(\xi):\xi\leq t\}$, $\tilde h(1)=1$, is non-decreasing with dense image, hence continuous. So is the extension of $\tilde\varphi^{-1}$; the two are inverse on dense sets, hence everywhere, and $\tilde h$ induces $h$.
\end{proof}

\begin{prop}\label{prop:characteristic}
\leavevmode
\begin{enumerate}[font=\normalfont]
\item[(a)] For any two marked tessellations $\sigma'$ and $\tau'$ there is exactly one $h\in\Homeo(\sircle)$ with $h\cdot\sigma'=\tau'$. It extends the matching $\varphi$.
\item[(b)] Fix a marked tessellation $\tau'_*=(\tau_*,e_*)$, the \defemph{reference}, and let $h_{\tau'}$ be the homeomorphism of (a) with $h_{\tau'}\cdot\tau'_*=\tau'$. Then $\tau'\mapsto h_{\tau'}$ is a bijection from the set of marked tessellations onto $\Homeo(\sircle)$, with inverse $h\mapsto h\cdot\tau'_*$.
\end{enumerate}
\end{prop}

\begin{proof}
(a) Suppose that $h\cdot\sigma'=\tau'$. Then $h$ maps the initial and terminal points of $d$ to those of $e$. Whenever $h$ maps $x,y$ to $\hat x,\hat y$, it maps the branch beyond $s$ onto the branch beyond $\hat s$, by \cref{lem:transport}, hence $F$ onto $\hat F$ and, preserving cyclic order, $u_i$ to $\hat u_i$. So $h=\varphi$ on the dense set $V(\sigma)$, which determines $h$. Conversely, by \cref{lem:tree-density}(b) and \cref{lem:matching,lem:extension}, $\varphi$ extends to some $h\in\Homeo(\sircle)$. By \cref{lem:matching}, $h$ maps the sides of each face of $\sigma$ onto those of the matched face; as every face of $\tau$ is matched, $h\cdot\sigma=\tau$, and $h\cdot d=e$ by the first step of the matching.

(b) By definition $h_{\tau'}\cdot\tau'_*=\tau'$; and $h\cdot\tau'_*$ is a marked tessellation (\cref{lem:transport}), with $h_{h\cdot\tau'_*}=h$ by uniqueness in (a).
\end{proof}

Following Penner, we call $h$ in (a) the \defemph{characteristic map} from $\sigma'$ to $\tau'$, and $h_{\tau'}$ that of $\tau'$; for triangulations see \cite[\S1.3 and p.~164]{penner_2} and \cite[\S1]{penner}, where it is built by matching triangles. For $p=3$ and Penner's reference, the Farey tessellation \cite[\S1]{penner}, (b) is \cite[Theorem~1]{penner}, contained in \cite[Theorem~2.3]{penner_2}. By uniqueness,
\begin{equation}\label{eq:characteristic-equivariance}
    h_{f\cdot\tau'}=f\circ h_{\tau'}\qquad(f\in\Homeo(\sircle))\,.
\end{equation}

\section{Flips and the generalised Ptolemy group}\label{sec:flips}

A flip replaces an edge of a tessellation with another diagonal of the polygon formed by its two faces. We define flips and the generalised Ptolemy group $\Pt_p(\tau'_*)$, the homeomorphisms that carry the reference $\tau'_*$ to a marked tessellation reachable by flips (\cref{sec:flip-def,sec:ptolemy}). Flips reach exactly the marked tessellations that differ from the reference inside a polygon formed by finitely many faces; moving the marked edge to a given diagonal needs an explicit sequence of flips (\cref{sec:reachable}). So the elements of $\Pt_p(\tau'_*)$ are the homeomorphisms that act on each branch beyond such a polygon by the map matching its faces in order, its branch map (\cref{sec:branch-maps}); \cref{sec:forests,sec:hecke} compute the branch maps of two references.

\subsection{Flips}\label{sec:flip-def}

\begin{defn}\label{def:flip}
Let $d$ be an edge of a tessellation, or a diagonal of a $p$-angulation of an ideal polygon, and let $v_0,\dots,v_{2n-1}$ be the vertices of the polygon $Q$ formed by the two faces with side $d$ (it has $2n$ vertices, as in \cref{lem:tree-density}(c)), in anticlockwise order, with $d=\{v_0,v_n\}$. The \defemph{flip} at $d$ replaces $d$ with ${\tilde d=\{v_1,v_{n+1}\}}$. If $d$ is the marked edge, oriented from $v_0$ to $v_n$, then $\tilde d$ becomes the marked edge, oriented from $v_1$ to $v_{n+1}$; otherwise the marked edge does not change.
\end{defn}

The flip moves each endpoint of $d$ to the next vertex of $Q$, so it does not depend on which endpoint is $v_0$. The diagonal $\tilde d$ cuts $Q$ into two ideal $p$-gons, so a flip yields a tessellation, or a $p$-angulation of the same polygon, with the same vertices. For $p=3$ it is Penner's elementary move \cite[\S2]{penner}; without the marking it is Morigi's mutation of $(m+2)$-angulations \cite[Definition~3.4]{morigi-2024}, with $m=p-2$.

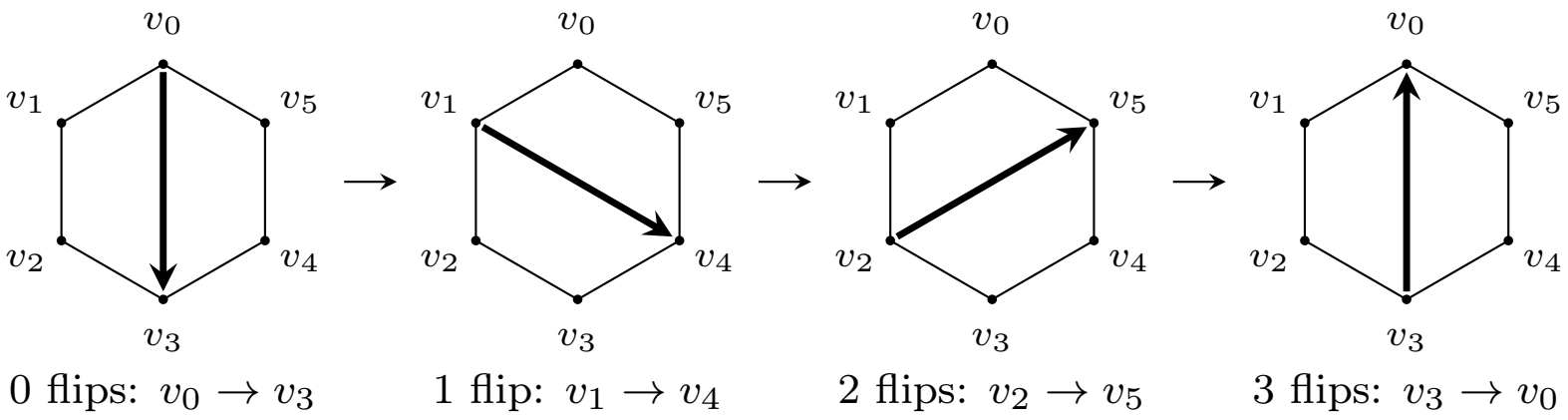
\begin{figure}[tbp]
\centering
\begin{tikzpicture}[>=stealth]
  \begin{scope}[xshift=0.0cm]
    \coordinate (p0) at (90.0000:0.78);
    \coordinate (p1) at (150.0000:0.78);
    \coordinate (p2) at (210.0000:0.78);
    \coordinate (p3) at (270.0000:0.78);
    \coordinate (p4) at (330.0000:0.78);
    \coordinate (p5) at (390.0000:0.78);
    \draw[figedge] (p0)--(p1)--(p2)--(p3)--(p4)--(p5)--cycle;
    \fill (p0) circle (0.9pt);
    \node[font=\scriptsize] at (90.0000:1.05) {$v_0$};
    \fill (p1) circle (0.9pt);
    \node[font=\scriptsize] at (150.0000:1.05) {$v_1$};
    \fill (p2) circle (0.9pt);
    \node[font=\scriptsize] at (210.0000:1.05) {$v_2$};
    \fill (p3) circle (0.9pt);
    \node[font=\scriptsize] at (270.0000:1.05) {$v_3$};
    \fill (p4) circle (0.9pt);
    \node[font=\scriptsize] at (330.0000:1.05) {$v_4$};
    \fill (p5) circle (0.9pt);
    \node[font=\scriptsize] at (390.0000:1.05) {$v_5$};
    \draw[->,line width=1.3pt,shorten >=1.5pt,shorten <=1.5pt] (p0)--(p3);
    \node[font=\footnotesize] at (0,-1.4) {0 flips: $v_0\to v_3$};
  \end{scope}
  \draw[->] (1.2,0)--(1.55,0);
  \begin{scope}[xshift=2.75cm]
    \coordinate (p0) at (90.0000:0.78);
    \coordinate (p1) at (150.0000:0.78);
    \coordinate (p2) at (210.0000:0.78);
    \coordinate (p3) at (270.0000:0.78);
    \coordinate (p4) at (330.0000:0.78);
    \coordinate (p5) at (390.0000:0.78);
    \draw[figedge] (p0)--(p1)--(p2)--(p3)--(p4)--(p5)--cycle;
    \fill (p0) circle (0.9pt);
    \node[font=\scriptsize] at (90.0000:1.05) {$v_0$};
    \fill (p1) circle (0.9pt);
    \node[font=\scriptsize] at (150.0000:1.05) {$v_1$};
    \fill (p2) circle (0.9pt);
    \node[font=\scriptsize] at (210.0000:1.05) {$v_2$};
    \fill (p3) circle (0.9pt);
    \node[font=\scriptsize] at (270.0000:1.05) {$v_3$};
    \fill (p4) circle (0.9pt);
    \node[font=\scriptsize] at (330.0000:1.05) {$v_4$};
    \fill (p5) circle (0.9pt);
    \node[font=\scriptsize] at (390.0000:1.05) {$v_5$};
    \draw[->,line width=1.3pt,shorten >=1.5pt,shorten <=1.5pt] (p1)--(p4);
    \node[font=\footnotesize] at (0,-1.4) {1 flip: $v_1\to v_4$};
  \end{scope}
  \draw[->] (3.95,0)--(4.3,0);
  \begin{scope}[xshift=5.5cm]
    \coordinate (p0) at (90.0000:0.78);
    \coordinate (p1) at (150.0000:0.78);
    \coordinate (p2) at (210.0000:0.78);
    \coordinate (p3) at (270.0000:0.78);
    \coordinate (p4) at (330.0000:0.78);
    \coordinate (p5) at (390.0000:0.78);
    \draw[figedge] (p0)--(p1)--(p2)--(p3)--(p4)--(p5)--cycle;
    \fill (p0) circle (0.9pt);
    \node[font=\scriptsize] at (90.0000:1.05) {$v_0$};
    \fill (p1) circle (0.9pt);
    \node[font=\scriptsize] at (150.0000:1.05) {$v_1$};
    \fill (p2) circle (0.9pt);
    \node[font=\scriptsize] at (210.0000:1.05) {$v_2$};
    \fill (p3) circle (0.9pt);
    \node[font=\scriptsize] at (270.0000:1.05) {$v_3$};
    \fill (p4) circle (0.9pt);
    \node[font=\scriptsize] at (330.0000:1.05) {$v_4$};
    \fill (p5) circle (0.9pt);
    \node[font=\scriptsize] at (390.0000:1.05) {$v_5$};
    \draw[->,line width=1.3pt,shorten >=1.5pt,shorten <=1.5pt] (p2)--(p5);
    \node[font=\footnotesize] at (0,-1.4) {2 flips: $v_2\to v_5$};
  \end{scope}
  \draw[->] (6.7,0)--(7.05,0);
  \begin{scope}[xshift=8.25cm]
    \coordinate (p0) at (90.0000:0.78);
    \coordinate (p1) at (150.0000:0.78);
    \coordinate (p2) at (210.0000:0.78);
    \coordinate (p3) at (270.0000:0.78);
    \coordinate (p4) at (330.0000:0.78);
    \coordinate (p5) at (390.0000:0.78);
    \draw[figedge] (p0)--(p1)--(p2)--(p3)--(p4)--(p5)--cycle;
    \fill (p0) circle (0.9pt);
    \node[font=\scriptsize] at (90.0000:1.05) {$v_0$};
    \fill (p1) circle (0.9pt);
    \node[font=\scriptsize] at (150.0000:1.05) {$v_1$};
    \fill (p2) circle (0.9pt);
    \node[font=\scriptsize] at (210.0000:1.05) {$v_2$};
    \fill (p3) circle (0.9pt);
    \node[font=\scriptsize] at (270.0000:1.05) {$v_3$};
    \fill (p4) circle (0.9pt);
    \node[font=\scriptsize] at (330.0000:1.05) {$v_4$};
    \fill (p5) circle (0.9pt);
    \node[font=\scriptsize] at (390.0000:1.05) {$v_5$};
    \draw[->,line width=1.3pt,shorten >=1.5pt,shorten <=1.5pt] (p3)--(p0);
    \node[font=\footnotesize] at (0,-1.4) {3 flips: $v_3\to v_0$};
  \end{scope}
\end{tikzpicture}
\caption{The flips at the marked diagonal of a hexagon, $p=4$, drawn schematically with chords. Each flip moves both endpoints one vertex anticlockwise. After $n=3$ flips the marked diagonal is back, reversed; after six the marked $p$-angulation is restored.}
\label{fig:flip-cycle}
\end{figure}

\begin{lem}\label{lem:cycle}
In \cref{def:flip}, flipping $k$ times, each time at the diagonal just created, replaces $d$ with $\{v_k,v_{k+n}\}$ (indices modulo $2n$), oriented from $v_k$ to $v_{k+n}$ if $d$ was marked from $v_0$ to $v_n$. So $n$ such flips restore $d$, reversed if it is marked, and $2n$ restore everything (\cref{fig:flip-cycle}); in particular every flip is undone by flips.
\end{lem}

\begin{proof}
After the flip at $\{v_k,v_{k+n}\}$, the two faces with side $\{v_{k+1},v_{k+n+1}\}$ again form $Q$, and numbering its vertices from $v_{k+1}$ gives the next step. For unmarked flips, this is \cite[Proposition~3.6]{morigi-2024}.
\end{proof}

\begin{lem}\label{lem:commute}
Let $f\in\Homeo(\sircle)$. If the flip at $d$ takes a marked tessellation $\tau'$ to $\sigma'$, then the flip at $f\cdot d$ takes $f\cdot\tau'$ to $f\cdot\sigma'$.
\end{lem}

\begin{proof}
By \cref{lem:transport}, the faces of $f\cdot\tau$ with side $f\cdot d$ are the images of the faces with side $d$, so they form the polygon $f\cdot Q$. Its vertices $f(v_0),\dots,f(v_{2n-1})$ are in anticlockwise order, as $f$ preserves cyclic order. So the flip at $f\cdot d$ replaces $f\cdot d$ with $f\cdot\tilde d$; if $d$ is marked, it carries the marked edge $f\cdot d$, oriented from $f(v_0)$ to $f(v_n)$, to $f\cdot\tilde d$, oriented from $f(v_1)$ to $f(v_{n+1})$.
\end{proof}

\subsection{The generalised Ptolemy group}\label{sec:ptolemy}

We define the group by its action on the reference; Penner's definition by words of flips gives the same group (\cref{rem:penner}).

\begin{defn}\label{def:ptolemy}
A marked tessellation $\sigma'$ is \defemph{reachable} from $\tau'$ if finitely many flips take $\tau'$ to $\sigma'$. For a reference $\tau'_*$, the \defemph{generalised Ptolemy group} is
\[
    \Pt_p(\tau'_*)=\{f\in\Homeo(\sircle): f\cdot\tau'_*\text{ is reachable from }\tau'_*\}.
\]
\end{defn}

By \cref{prop:characteristic}(b), $\Pt_p(\tau'_*)$ consists of the characteristic maps $h_{\sigma'}$ of the marked tessellations $\sigma'$ reachable from $\tau'_*$.

\begin{prop}\label{prop:subgroup}
$\Pt_p(\tau'_*)$ is a subgroup of $\Homeo(\sircle)$, and $\Pt_p(k\cdot\tau'_*)=k\,\Pt_p(\tau'_*)\,k^{-1}$ for $k\in\Homeo(\sircle)$.
\end{prop}

\begin{proof}
Reachability is transitive, symmetric by \cref{lem:cycle}, and preserved by every $f\in\Homeo(\sircle)$ by \cref{lem:commute}. Let $f,g\in\Pt_p(\tau'_*)$. Then $fg\cdot\tau'_*$ is reachable from $f\cdot\tau'_*$, which is reachable from $\tau'_*$. And $\tau'_*$ is reachable from $f\cdot\tau'_*$, so $f^{-1}\cdot\tau'_*$ is reachable from $f^{-1}f\cdot\tau'_*=\tau'_*$. Finally, $fk\cdot\tau'_*$ is reachable from $k\cdot\tau'_*$ if and only if $k^{-1}fk\cdot\tau'_*$ is reachable from $\tau'_*$.
\end{proof}

As $\Homeo(\sircle)$ acts transitively on marked tessellations (\cref{prop:characteristic}), the groups $\Pt_p(\tau'_*)$ for different references are conjugate. We write $\Pt_p$ for the abstract group.

\begin{rem}[Penner's definition]\label{rem:penner}
For $p=3$, Penner defines the group by words of flips \cite[\S2, pp.~300--301]{penner}; the same definition works for every $p$ and gives $\Pt_p(\tau'_*)$. A letter is an edge $d$ of $\tau_*$; it acts on a marked tessellation $\tau'$ by the flip at $h_{\tau'}\cdot d$, and words act letter by letter, $(vu)\cdot\tau'=v\cdot(u\cdot\tau')$. Put $h_w=h_{w\cdot\tau'_*}$. By \cref{lem:commute} with $f=h_{\tau'}$, the flip at $h_{\tau'}\cdot d$ takes $\tau'=h_{\tau'}\cdot\tau'_*$ to $h_{\tau'}\cdot(d\cdot\tau'_*)$, so $h_{d\cdot\tau'}=h_{\tau'}\circ h_d$ by \eqref{eq:characteristic-equivariance}; induction on the length of words gives
\begin{equation}\label{eq:word-equivariance}
    h_{w\cdot\tau'}=h_{\tau'}\circ h_w,\qquad h_{vu}=h_u\circ h_v.
\end{equation}
Put $u\sim v$ if $u\cdot\tau'_*=v\cdot\tau'_*$, that is, if $h_u=h_v$. Although $\sim$ is defined at the single point $\tau'_*$, \eqref{eq:word-equivariance} shows that $u\sim v$ implies $wu\sim wv$ and $uw\sim vw$; so the words modulo $\sim$ form a monoid, and $[w]\mapsto h_w^{-1}$ is an injective homomorphism. As the flip at an edge $s$ of $\tau$ is the action of the letter $h_{\tau'}^{-1}\cdot s$, the maps $h_w$ are the characteristic maps of the marked tessellations reachable from $\tau'_*$; so the image is $\Pt_p(\tau'_*)$, a group by \cref{prop:subgroup}, and the words modulo $\sim$ form a group isomorphic to it. The inverse is needed because $[w]\mapsto h_w$ reverses products; for $p=3$, this is the anti-isomorphism $g\mapsto f_g$ of Funar, Kapoudjian and Sergiescu \cite[\S3.2]{FKS2012}, whose Theorem~3.2 states that the Ptolemy group is anti-isomorphic to Thompson's group~$T$.
\end{rem}

\subsection{Reachable tessellations}\label{sec:reachable}

We show that the marked tessellations reachable from the reference are those that differ from it only inside a polygon formed by finitely many faces. Inside such a polygon this is a statement about $p$-angulations: any two are connected by flips (\cref{lem:unmarked}), and so are any two with marked diagonals (\cref{lem:marked}).

A $p$-angulation with $k$ faces has $2+k(p-2)$ vertices, by the induction of \cref{lem:tree-density}(c). A \defemph{fan} at a vertex $v$ is a $p$-angulation in which every face has vertex $v$.

\begin{lem}\label{lem:unmarked}
Every $p$-angulation of an ideal polygon $P$ is connected by flips to the fan at any vertex $v$ of $P$, and this fan is unique. Hence any two $p$-angulations of $P$ are connected by flips.
\end{lem}

The second statement is Morigi's \cite[Lemma~4.7 and Proposition~3.6]{morigi-2024}; we include the proof, since \cref{lem:marked} uses the fan and its diagonals.

\begin{proof}
Suppose that some face does not have vertex $v$. The faces form a tree, as in \cref{lem:tree-density}(a), so there are adjacent faces $F$ and $G$ with $v$ a vertex of $F$ but not of $G$; their common side $d$ does not end at $v$. Number the vertices of $Q=F\cup d\cup G$ as in \cref{def:flip}, with $F$ on the side of $v_1,\dots,v_{n-1}$; then $v=v_l$ with $0<l<n$, and $l$ flips replace $d$ with $\{v_l,v_{l+n}\}$ (\cref{lem:cycle}). Both new faces have vertex $v$, and the faces outside $Q$ do not change, so the number of faces at $v$ grows. Repeating this reaches a fan at $v$.

Let $v=w_0,w_1,\dots,w_{N-1}$ be the vertices of $P$ in anticlockwise order, and $k$ the number of faces, so that $N=2+k(p-2)$. In a fan at $w_0$ every diagonal ends at $w_0$, since the faces on the far side of a diagonal not ending at $w_0$ do not have vertex $w_0$. Two consecutive diagonals $\{w_0,w_a\}$ and $\{w_0,w_b\}$, $a<b$, bound the face with vertices $w_0,w_a,\dots,w_b$, so $b=a+p-2$; the same holds with $w_a=w_1$ for the first face and $w_b=w_{N-1}$ for the last. Hence the diagonals are $\{w_0,w_{1+j(p-2)}\}$ for $1\leq j\leq k-1$; for $p=4$ and an octagon, they are $\{w_0,w_3\}$ and $\{w_0,w_5\}$. As flips are undone by flips (\cref{lem:cycle}), any two $p$-angulations of $P$ are connected through this fan.
\end{proof}

\begin{lem}\label{lem:marked}
Any two $p$-angulations of an ideal polygon, each with a marked oriented diagonal, are connected by flips, the marking being carried as in \cref{def:flip}.
\end{lem}

\begin{figure}[tbp]
\centering
\input{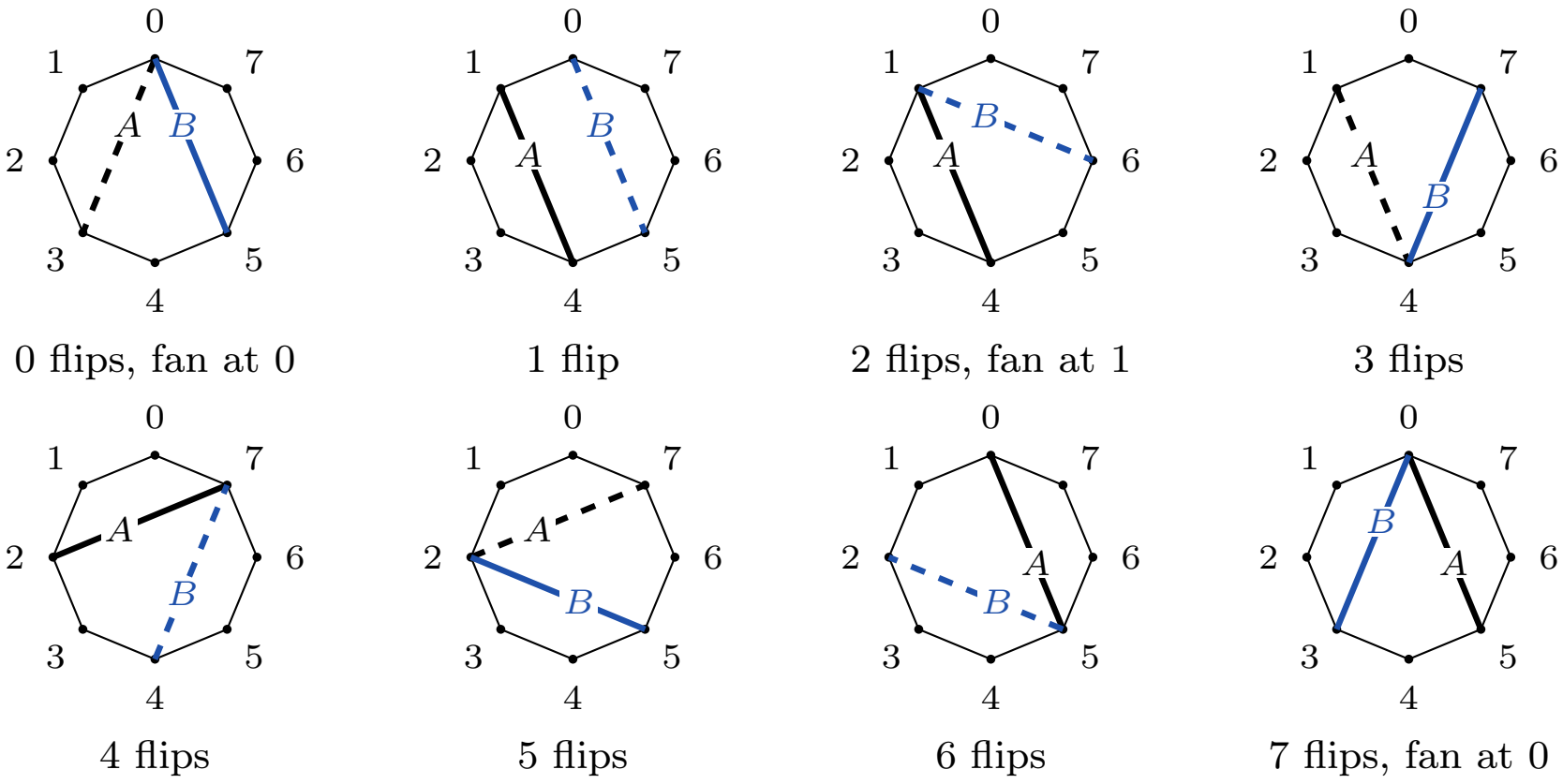}
\caption{The label swap of \cref{lem:marked} for $p=4$, in an octagon with vertices $0,\dots,7$, drawn schematically with chords. $A$ starts on $\{0,3\}$ and $B$ on $\{0,5\}$. The fan at $0$ (top left) is flipped to the fan at $1$ (two flips), and back to the fan at $0$ with $A$ and $B$ exchanged (five flips). Each panel shows the result of flipping the diagonal drawn dashed in the previous panel.}
\label{fig:swap}
\end{figure}

\begin{proof}
By \cref{lem:unmarked}, flips take the first $p$-angulation to the second, carrying the marked diagonal to some diagonal $e$. Its orientation can be fixed at the end: $n$ flips at it reverse it and change nothing else (\cref{lem:cycle}). So, ignoring orientations, it suffices to move the mark from $e$ to the target diagonal while restoring the $p$-angulation. As the faces form a tree, $e$, the diagonals crossed by the path of faces from $e$ to the target, and the target are consecutively sides of a common face; so we may assume that $e$ and the target $e'$ are sides of a common face $F$.

Let $R$ be the polygon formed by $F$ and its neighbours across $e$ and $e'$; it has $3n-1$ vertices. By \cref{lem:unmarked}, flips inside $R$ lead to a fan of $R$; number the vertices of $R$ anticlockwise as $0,\dots,3n-2$ from the common vertex of its faces, so that its diagonals are $A_0=\{0,n\}$ and $B_0=\{0,2n-1\}$. We label them $A$ and $B$; a flip carries the label of $d$ to $\tilde d$, as for the mark. Below we give flips that restore this fan and exchange the labels. So the flips to the fan carry $e$ and $e'$ to the two diagonals of the fan, the flips below exchange the labels on these, and undoing the flips to the fan (\cref{lem:cycle}) carries the diagonals back to $e$ and $e'$ and restores the $p$-angulation of $R$. The mark travels like a label, so it ends on~$e'$.

For $i=0,\dots,n-3$, flip $A_i$ and then $B_i$: these single flips (checked as for the table below) give
\[
    A_{i+1}=\{i+1,\,i+n+1\},\qquad B_{i+1}=\{i+1,\,i+2n\},
\]
the fan at $i+1$. So this stage moves the fan from vertex $0$ to vertex $n-2$; for $p=3$ it is empty. From the fan at $n-2$, the following five single flips lead back to the fan at $0$, with the labels exchanged:
\begin{center}
\begin{tabular}{lll}
\toprule
flip at & new diagonal & other diagonal\\
\midrule
$B=\{n-2,3n-3\}$ & $\{2n-2,3n-2\}$ & $A=\{n-2,2n-2\}$\\
$A=\{n-2,2n-2\}$ & $\{n-1,3n-2\}$ & $B=\{2n-2,3n-2\}$\\
$B=\{2n-2,3n-2\}$ & $\{n-1,2n-1\}$ & $A=\{n-1,3n-2\}$\\
$A=\{n-1,3n-2\}$ & $\{0,2n-1\}$ & $B=\{n-1,2n-1\}$\\
$B=\{n-1,2n-1\}$ & $\{0,n\}$ & $A=\{0,2n-1\}$\\
\bottomrule
\end{tabular}
\end{center}
To check a row, delete from the list $0,\dots,3n-2$ the vertices of the face cut off by the other diagonal, except its endpoints; what remains are the vertices of $Q$, and moving each endpoint of the flipped diagonal to the next vertex of $Q$ gives the new diagonal, which carries the flipped label. The two stages take $2(n-2)+5=2p-1$ flips. For $p=3$ the five flips are, up to reflection, the pentagon swap of Bose, Lubiw, Pathak and Verdonschot \cite[\S3, Figure~2]{bose-labels}; \cref{fig:swap} shows $p=4$.
\end{proof}

\begin{defn}\label{def:finite-modification}
A marked tessellation $\sigma'=(\sigma,d)$ is a \defemph{finite modification} of $\tau'=(\tau,e)$ if, for some polygon $P$ formed by a finite connected set of faces of $\tau$, the tessellations $\sigma$ and $\tau$ have the same edges disjoint from $P$.
\end{defn}

Then the faces of $\sigma$ in $P$ have their vertices among those of $P$, as the edges of $\sigma$ cannot cross the sides of $P$, which are edges of $\sigma$; so $\sigma$ is obtained from $\tau$ by replacing the $p$-angulation of $P$ with another one; in particular $V(\sigma)=V(\tau)$. The definition puts no condition on the marked edge $d$. Any finite set of faces lies in the polygon $P_r$ formed by the faces at distance at most $r$ from a fixed face, for large $r$; so $P$ may be enlarged at will.

\begin{cor}\label{cor:admissible}
A marked tessellation is reachable from $\tau'_*$ if and only if it is a finite modification of $\tau'_*$.
\end{cor}

\begin{proof}
Suppose that flips at $d_1,\dots,d_m$ take $\tau'_*$ to $\sigma'_1,\dots,\sigma'_m$. Flips do not move vertices, so the polygons $Q_1,\dots,Q_m$ formed by the two faces at $d_1,\dots,d_m$ have their vertices in $V(\tau_*)$, and these lie among the vertices of some $P=P_r$. As $P$ is convex, $Q_j\subseteq P$, so the $j$th flip changes only edges in $P$. Hence $\sigma_m$ has the same edges as $\tau_*$ disjoint from $P$, and $\sigma'_m$ is a finite modification.

Conversely, let $\sigma'=(\sigma,d)$ be a finite modification of $\tau'_*$ with polygon $P$. Enlarge $P$ so that it contains the faces of $\tau_*$ with side $e_*$ and the faces of $\sigma$ with side $d$ (those not in $P$ are faces of $\tau_*$). Then $\tau_*$ and $\sigma$ restrict to $p$-angulations of $P$ with marked diagonals $e_*$ and $d$. By \cref{lem:marked}, flips at diagonals of $P$ connect them, and they do not change the edges disjoint from $P$.
\end{proof}

\subsection{Branch maps}\label{sec:branch-maps}

\Cref{cor:admissible} characterises $\Pt_p(\tau'_*)$ by edges; we translate this into a property of $f$ on the circle. For a tessellation $\tau$ and a closed arc $I$, let $\tau_I$ be the set of edges of $\tau$ with both endpoints in $I$.

\begin{defn}\label{def:branch-map}
Let $s$ and $t$ be edges of a tessellation $\tau$, and $I$ and $J$ closed arcs between their endpoints. Orient $s$ so that $I$ runs anticlockwise from its initial to its terminal point, and $t$ likewise. The \defemph{branch map} $\beta_{s,t}\colon I\to J$ is the restriction to $I$ of the characteristic map from $(\tau,s)$ to $(\tau,t)$.
\end{defn}

By \cref{lem:transport}, $\beta_{s,t}$ maps $I$ onto $J$ and $\tau_I$ onto $\tau_J$. The arcs are part of the data.

\begin{lem}\label{lem:rigidity}
In \cref{def:branch-map}, let $f\in\Homeo(\sircle)$ map $I$ onto $J$ and $\tau_I$ onto $\tau_J$. Then $f=\beta_{s,t}$ on $I$.
\end{lem}

\begin{proof}
Let $h$ be the characteristic map from $(\tau,s)$ to $(\tau,t)$. We follow the uniqueness part of \cref{prop:characteristic}(a) inside the branch beyond $s$, using $\tau_I$ instead of \cref{lem:transport}. Both $f$ and $h$ map the initial and terminal points of $s$ to those of $t$. Suppose that they agree at the endpoints of an edge $s'\in\tau_I$, and let $I'\subseteq I$ be the arc between them; the \emph{arc in $I'$} of an edge in $\tau_{I'}$ is the arc between its endpoints inside $I'$. By the description of branches, the other sides of the root $F$ of the branch beyond $s'$ on the side of $I'$ are the edges of $\tau_{I'}\setminus\{s'\}$ whose arcs in $I'$ are maximal. As $f$ maps $\tau_{I'}$ onto $\tau_{f(I')}=\tau_{h(I')}$ preserving cyclic order, it maps these sides onto those of the root $h\cdot F$ of the branch beyond $h\cdot s'$ on the side of $h(I')$, in order; so $f=h$ at the vertices of $F$. By induction along the branch, $f=h$ at the endpoints of every edge in $\tau_I$, as each is $s$ or a side of a face of the branch. Every vertex $v$ in $I$ is such an endpoint: an edge of $\tau$ at $v$ does not meet $s$, so it lies in $\tau_I$ by the linking fact. So $f=h$ on $V(\tau)\cap I$, which is dense in $I$ by \cref{lem:tree-density}(b); as both are continuous, $f=h$ on $I$.
\end{proof}

For a polygon $P$ formed by finitely many faces, each side $s$ has its arc $I$, which contains no other vertex of $P$; if $f\in\Homeo(\sircle)$ maps $V(P)$ onto the vertices of a polygon $P'$, then $f\cdot s$ is a side of $P'$ with arc $f(I)$, and $\beta_{s,f\cdot s}$ is taken with respect to these arcs.

\begin{prop}\label{prop:branch}
Let $f\in\Homeo(\sircle)$, and let $\tau'_*=(\tau_*,e_*)$ be a marked tessellation. The following are equivalent:
\begin{enumerate}[font=\normalfont]
\item[(1)] $f\in\Pt_p(\tau'_*)$;
\item[(2)] there is a polygon $P_+$ formed by a finite connected set of faces of $\tau_*$ such that $f\cdot\tau_*$ and $\tau_*$ have the same edges disjoint from $P_+$;
\item[(3)] there are polygons $P_-$ and $P_+$ formed by finite connected sets of faces of $\tau_*$ such that $f(V(P_-))=V(P_+)$ and, for every side $s$ of $P_-$ with arc $I$, $f=\beta_{s,f\cdot s}$ on $I$.
\end{enumerate}
Moreover, $P_-$ and $P_+$ in (3) can be chosen to contain the faces of $\tau_*$ with side $e_*$; \cref{thm:main} uses this.
\end{prop}

\begin{proof}
(1)$\,\Leftrightarrow\,$(2) is \cref{cor:admissible}.

(2)$\,\Rightarrow\,$(3). Enlarge $P_+$ so that it contains the faces of $\tau_*$ with side $e_*$ and the faces of $f\cdot\tau_*$ with side $f\cdot e_*$ (those not in $P_+$ are faces of $\tau_*$). The sides of $P_+$ are edges of $\tau_*$ disjoint from $P_+$, hence edges of $f\cdot\tau_*$; so $P_+$ is a polygon of $f\cdot\tau_*$, formed by a finite connected set of faces of $f\cdot\tau_*$ (\cref{lem:tree-density}(c)). By \cref{lem:transport}, these are the polygons $f\cdot F$ for the faces $F$ in a finite set $\mathcal F$ of faces of $\tau_*$, which is connected because $F\mapsto f\cdot F$ is an isomorphism of dual trees. So $\mathcal F$ forms a polygon $P_-$ with $f\cdot P_-=P_+$, and $P_-$ contains the faces with side $e_*$. Let $s$ be a side of $P_-$ with arc $I$. The map $f$ takes $(\tau_*)_I$ onto $(f\cdot\tau_*)_{f(I)}$, which equals $(\tau_*)_{f(I)}$, since edges with both endpoints in $f(I)$ do not meet $P_+$. By \cref{lem:rigidity}, $f=\beta_{s,f\cdot s}$ on $I$.

(3)$\,\Rightarrow\,$(2). The edges of $\tau_*$ that meet $P_-$ are diagonals of $P_-$, and $f$ maps them to diagonals of $P_+$, as it preserves cyclic order. Every other edge lies in $(\tau_*)_I$ for the arc $I$ of a side $s$ of $P_-$, and $\beta_{s,f\cdot s}$, hence $f$, maps $(\tau_*)_I$ onto $(\tau_*)_{f(I)}$. The arcs $f(I)$ are those of the sides of $P_+$, so the edges of $f\cdot\tau_*$ disjoint from $P_+$ are exactly those of $\tau_*$.
\end{proof}

\section{The cyclotomic tessellation and Theorem A}\label{sec:forests}

By \cref{prop:branch}, computing $\Pt_p(\tau'_*)$ amounts to computing the branch maps of $\tau_*$. We choose a reference for which they are as simple as possible: the cyclotomic tessellation, whose vertices are roots of unity and whose edges span the arcs of a repeated $n$-fold subdivision of the circle, so that the branch maps between these arcs are affine in the angle coordinate (\cref{sec:cyclotomic}). Its group is $T_{n,2}$ (\cref{thm:main}), which \cref{sec:T-forests} describes by pairs of forests.

\subsection{The cyclotomic tessellation}\label{sec:cyclotomic}

From now on we write a point of $\sircle$ by its coordinate $x\in\R/2\Z$, via $x\mapsto e^{\pi\mathrm i x}$; so the anticlockwise arc from $a$ to $b$ is $[a,b]$, taken modulo~$2$. Let $D_n=\Z[1/n]/2\Z$, a dense subset. A \defemph{standard interval} is an arc $[jn^{-k},(j+1)n^{-k}]$ with integers $k\geq0$, its \defemph{level}, and $0\leq j<2n^k$. It lies in $[0,1]$ or $[1,2]$, the standard intervals of level~$0$, and it is the union of its $n$ \defemph{children}, the standard intervals of level $k+1$ inside it. Two standard intervals are nested or have disjoint interiors.

\begin{defn}\label{def:cyclotomic}
The \defemph{cyclotomic tessellation} $\tau_{\mathrm{cyc}}$ is the set of geodesics $\{a,b\}$ over the standard intervals $[a,b]$. Its marked edge is $e_{\mathrm{cyc}}=\{0,1\}$, from $0$ to $1$; we write $\tau'_{\mathrm{cyc}}=(\tau_{\mathrm{cyc}},e_{\mathrm{cyc}})$.
\end{defn}

\begin{figure}[tbp]
\centering
\input{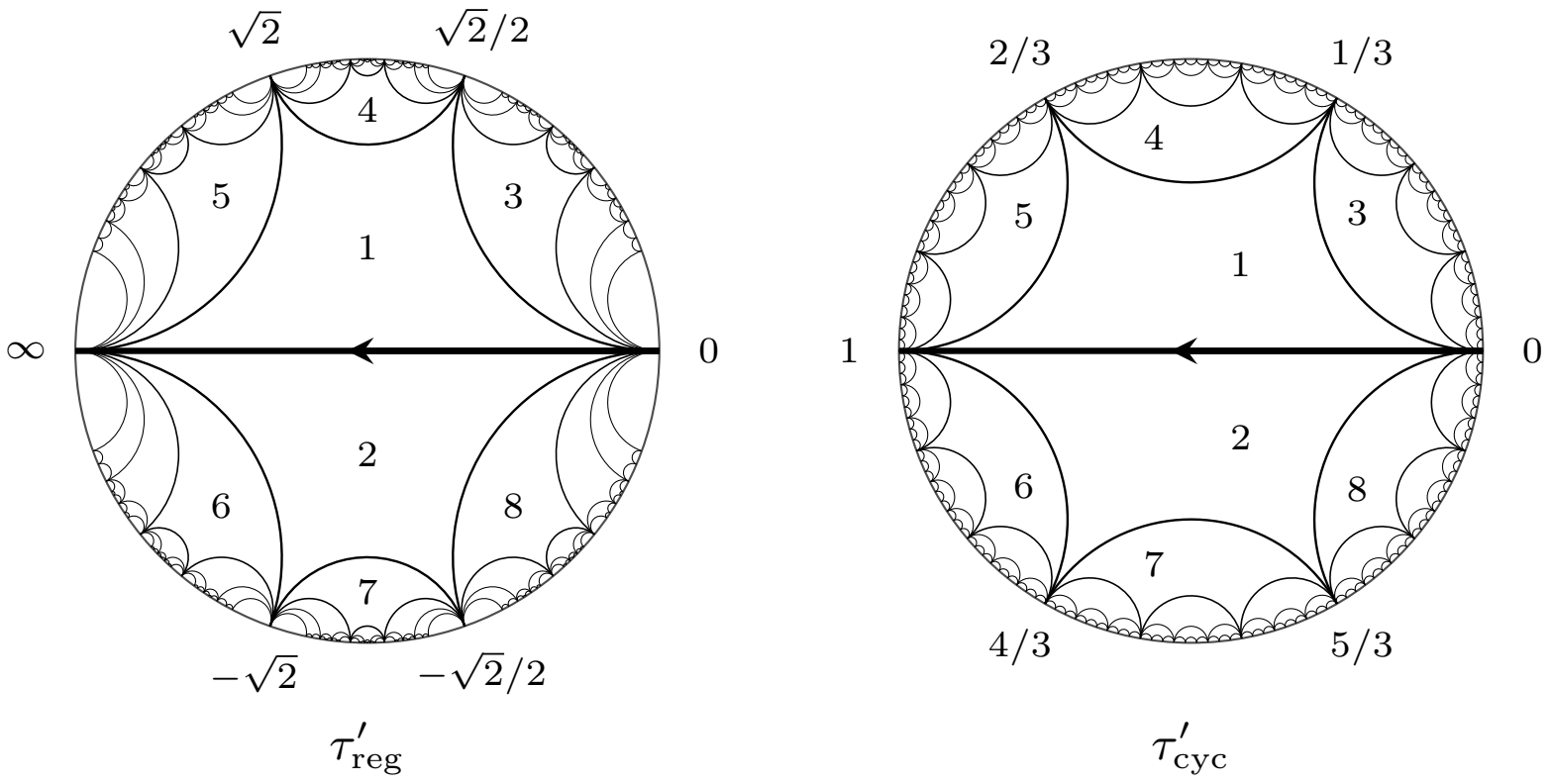}
\caption{The characteristic map $q_4$ from $\tau'_{\mathrm{reg}}$ (left; \cref{sec:hecke}) to $\tau'_{\mathrm{cyc}}$ (right), $p=4$, on the faces of depth at most~$3$. Faces with the same number, and labelled vertices, correspond. The left disc is $\mathbb H$ under $z\mapsto(\mathrm i-z)/(z+\mathrm i)$, the Cayley transform of \cref{sec:hecke} followed by a half-turn, so that both marked edges run from right to left. On the left all faces are congruent; on the right each face cuts the arc of its side towards the marked edge into thirds.}
\label{fig:regular-cyclotomic}
\end{figure}

Its edges end at the points of $D_n$, the roots of unity of order $2n^k$, $k\geq0$; hence the name. For $p=3$ it is Penner's dyadic tessellation \cite[p.~302, Figure~3]{penner}; the left of \cref{fig:characteristic} shows it for $p=4$. We show that it is a tessellation by transporting any tessellation onto it; \cref{fig:regular-cyclotomic} shows this for the regular tessellation of \cref{sec:hecke} and $p=4$.

\begin{lem}\label{lem:cyclotomic}
Let $\tau'_*=(\tau_*,e_*)$ be a marked tessellation. There is a homeomorphism ${q_p\in\Homeo(\sircle)}$, depending on $\tau'_*$, with $q_p\cdot\tau'_*=\tau'_{\mathrm{cyc}}$. Hence $\tau'_{\mathrm{cyc}}$ is a marked tessellation, and $q_p$ is the characteristic map from $\tau'_*$ to $\tau'_{\mathrm{cyc}}$. The faces of $\tau_{\mathrm{cyc}}$ are the ideal polygons $F_I$ with vertices $a+i(b-a)/n$, $0\leq i\leq n$, for the standard intervals $I=[a,b]$.
\end{lem}

\begin{proof}
We define $q_p$ on $V(\tau_*)$ by the matching rule of \cref{sec:characteristic}, with standard intervals in place of the branches of a second tessellation. Whenever the endpoints $u,v$ of an edge $s$ of $\tau_*$ have been mapped to $a,b$, where $[a,b]$ is a standard interval, let $u=u_0,u_1,\dots,u_n=v$ be the vertices, in anticlockwise order, of the root of the branch beyond $s$ on the side of the anticlockwise arc from $u$ to $v$; map $u_i$ to $a+i(b-a)/n$, and apply the rule to $u_{i-1},u_i$ and the $i$th child of $[a,b]$. Start with $u,v$ the initial and terminal points of $e_*$, mapped to $0,1$, and $[a,b]=[0,1]$; then with $u,v$ exchanged and $[a,b]=[1,2]$.

The proof of \cref{lem:matching} applies, with the children of a standard interval in place of the children of a face, and with $n^{-j}\Z/2\Z$ in place of $V(\hat P_j)$: the interval $[a,b]$ adds the points $a+i(b-a)/n$, $0<i<n$, and a point $mn^{-k-1}$ of $D_n$, $n\nmid m$, is added by the unique standard interval of level $k$ that contains it in its interior. So this defines a bijection $V(\tau_*)\to D_n$ that preserves cyclic order. Both sets are dense, $V(\tau_*)$ by \cref{lem:tree-density}(b), so it extends to some $q_p\in\Homeo(\sircle)$ by \cref{lem:extension}. Of the two faces with side $s\neq e_*$, the one of smaller depth has $s$ as its side $\{u_{i-1},u_i\}$ for some $i$, so $q_p$ maps $s$ to the geodesic over the $i$th child of a standard interval; and every standard interval of positive level arises once. So $q_p\cdot\tau_*=\tau_{\mathrm{cyc}}$ and $q_p\cdot e_*=e_{\mathrm{cyc}}$, with the initial point $0$. By \cref{lem:transport}, $\tau'_{\mathrm{cyc}}$ is a marked tessellation with the faces $q_p\cdot F$, which are the polygons $F_I$; by \cref{prop:characteristic}(a), $q_p$ is the characteristic map.
\end{proof}

So $F_I$ is the root of the branch beyond the edge over $I$ on the side of $I$, and its children are the faces $F_{I_1},\dots,F_{I_n}$ of the children $I_1,\dots,I_n$ of~$I$. This branch consists of the faces $F_J$ for the standard intervals $J\subseteq I$, and $(\tau_{\mathrm{cyc}})_I$ consists of the edges over these $J$, since standard intervals are nested or have disjoint interiors.

\begin{lem}\label{lem:affine}
Let $s$ and $t$ be the edges of $\tau_{\mathrm{cyc}}$ over standard intervals $I$ and $J$. The branch map $\beta_{s,t}\colon I\to J$ is the increasing affine map, and it maps the standard intervals inside $I$ onto those inside $J$.
\end{lem}

\begin{proof}
Let $I=[a,a+n^{-k}]$ and $J=[b,b+n^{-l}]$, and let $\alpha(x)=b+n^{k-l}(x-a)$. For $m\geq0$ and $0\leq j<n^m$, $\alpha$ maps
\[
    [a+jn^{-k-m},\,a+(j+1)n^{-k-m}]\quad\text{onto}\quad[b+jn^{-l-m},\,b+(j+1)n^{-l-m}];
\]
as $a\in n^{-k}\Z$ and $b\in n^{-l}\Z$, these are the standard intervals of level $k+m$ inside $I$ and of level $l+m$ inside $J$. So $\alpha$, extended affinely from the complementary arc of $I$ onto that of $J$, is a homeomorphism of $\sircle$ that maps $(\tau_{\mathrm{cyc}})_I$ onto $(\tau_{\mathrm{cyc}})_J$, and $\alpha=\beta_{s,t}$ on $I$ by \cref{lem:rigidity}.
\end{proof}

\subsection{The Brown--Thompson group and forests}\label{sec:T-forests}

We recall $T_{n,2}$ and its description by pairs of forests, and translate the forests into polygons of $\tau_{\mathrm{cyc}}$.

\begin{defn}\label{def:brown-thompson}
The \defemph{Brown--Thompson group} $T_{n,2}$ consists of the orientation-preserving homeomorphisms $f$ of $\R/2\Z$ that are piecewise linear with finitely many breakpoints, all in $D_n$, with slopes in $n^{\Z}$ and with $f(D_n)=D_n$.
\end{defn}

This is Brown's group $T_{n,2}$, which he defines by pairs of forests \cite[\S4A]{brown_1987} (see \cref{lem:PL-forests}), and Stein's $T(2,\Z[1/n],\langle n\rangle)$ \cite[p.~477]{stein-thompson-groups}. A \defemph{forest partition} is a partition of $\R/2\Z$ into finitely many standard intervals. It is recorded by a forest with the two roots $[0,1]$ and $[1,2]$, in which each standard interval has no children or all its $n$ children, and whose leaves are the intervals of the partition \cite[\S4A and p.~56]{brown_1987}. It has \defemph{positive level} if all its intervals do, that is, if it contains neither $[0,1]$ nor $[1,2]$. A \defemph{cyclic forest pair} consists of two forest partitions with equally many intervals and a bijection between them that preserves cyclic order; it defines the homeomorphism of $\R/2\Z$ that maps each interval increasingly and affinely onto its partner.

\begin{lem}\label{lem:PL-forests}
The homeomorphisms defined by cyclic forest pairs are exactly the elements of $T_{n,2}$. Each element of $T_{n,2}$ is defined by a pair whose two forest partitions have positive level.
\end{lem}

For $F_{n,r}$ acting on $[0,r]$, the first statement is Brown's Proposition~4.4, whose proof he credits to M.~Brin; he adds that $T_{n,r}$ is represented on the circle in the same way \cite[\S4B, p.~56]{brown_1987}. We include the short proof, as \cref{thm:main} uses the second statement.

\begin{proof}
An increasing affine map from a standard interval $I$ of level $k$ onto one $J$ of level $l$ has the form $x\mapsto b+n^{k-l}(x-a)$ with $a,b\in\Z[1/n]$, so it maps $D_n\cap I$ onto $D_n\cap J$; so a pair defines an element of $T_{n,2}$. Conversely, let $f\in T_{n,2}$, and lift it to an increasing map $\tilde f$ of $\R$ with $\tilde f(x+2)=\tilde f(x)+2$. On each of its finitely many pieces in $[0,2]$, $\tilde f(x)=n^cx+d$, where $d\in\Z[1/n]$ because $\tilde f$ maps $\Z[1/n]$ into itself. Choose $N\geq1$ such that $n^{-N}\Z$ contains the breakpoints, and $N-c\geq1$ and $n^{N-c}d\in\Z$ for every piece. Then $\tilde f$ maps each interval $[jn^{-N},(j+1)n^{-N}]$, which lies in one piece, onto $[m n^{-L},(m+1)n^{-L}]$ with $L=N-c\geq1$ and $m=j+n^Ld\in\Z$, a standard interval modulo~$2$. So $f$ maps the forest partition into the standard intervals of level $N$ onto a forest partition, affinely on each interval and preserving cyclic order, and both partitions have positive level.
\end{proof}

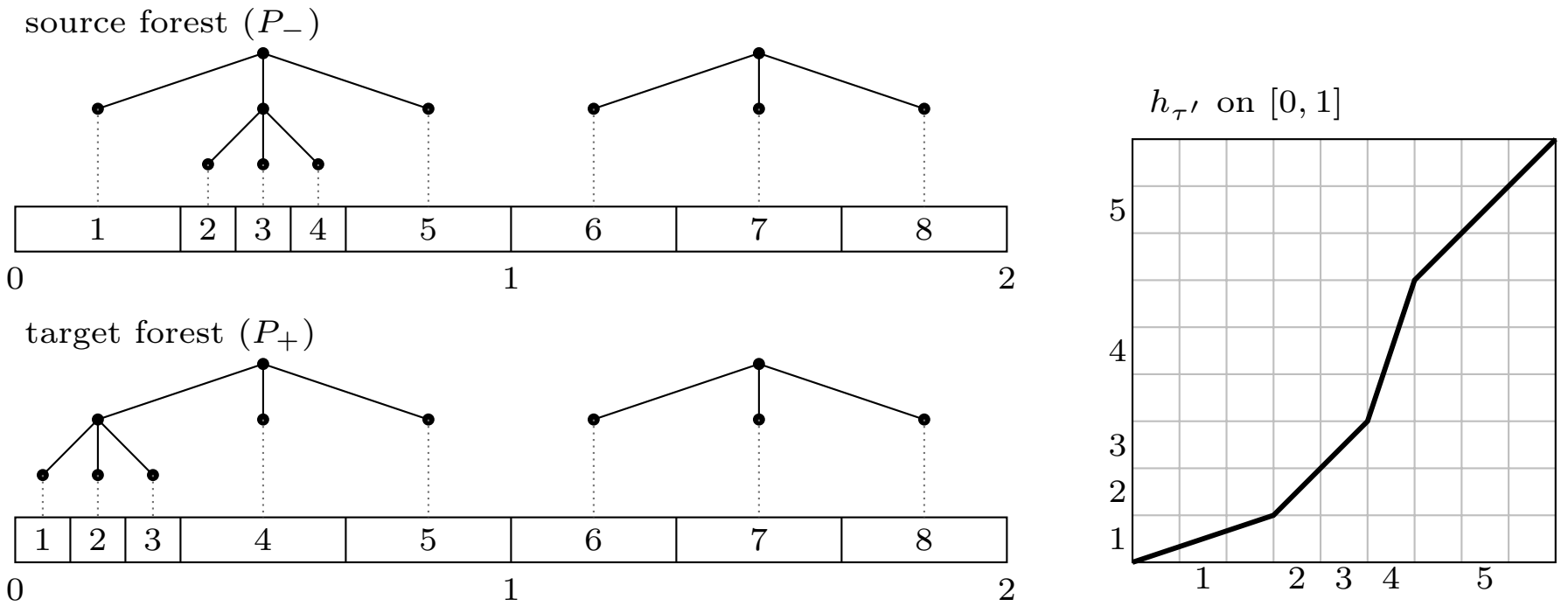
\begin{figure}[tbp]
\centering
\begin{tikzpicture}[>=stealth,font=\scriptsize]
  \draw (1.8750,0.0000)--(0.6250,-0.4200);
  \draw (1.8750,0.0000)--(1.8750,-0.4200);
  \draw (1.8750,0.0000)--(3.1250,-0.4200);
  \draw (1.8750,-0.4200)--(1.4583,-0.8400);
  \draw (1.8750,-0.4200)--(1.8750,-0.8400);
  \draw (1.8750,-0.4200)--(2.2917,-0.8400);
  \draw (5.6250,0.0000)--(4.3750,-0.4200);
  \draw (5.6250,0.0000)--(5.6250,-0.4200);
  \draw (5.6250,0.0000)--(6.8750,-0.4200);
  \fill (1.8750,0.0000) circle (1.3pt);
  \fill (0.6250,-0.4200) circle (1.3pt);
  \fill (1.8750,-0.4200) circle (1.3pt);
  \fill (1.4583,-0.8400) circle (1.3pt);
  \fill (1.8750,-0.8400) circle (1.3pt);
  \fill (2.2917,-0.8400) circle (1.3pt);
  \fill (3.1250,-0.4200) circle (1.3pt);
  \fill (5.6250,0.0000) circle (1.3pt);
  \fill (4.3750,-0.4200) circle (1.3pt);
  \fill (5.6250,-0.4200) circle (1.3pt);
  \fill (6.8750,-0.4200) circle (1.3pt);
  \draw (0.0000,-1.1600) rectangle (7.5000,-1.5000);
  \node at (0.6250,-1.3300) {$1$};
  \draw[densely dotted,black!55] (0.6250,-0.4200)--(0.6250,-1.1600);
  \draw (1.2500,-1.1600)--(1.2500,-1.5000);
  \node at (1.4583,-1.3300) {$2$};
  \draw[densely dotted,black!55] (1.4583,-0.8400)--(1.4583,-1.1600);
  \draw (1.6667,-1.1600)--(1.6667,-1.5000);
  \node at (1.8750,-1.3300) {$3$};
  \draw[densely dotted,black!55] (1.8750,-0.8400)--(1.8750,-1.1600);
  \draw (2.0833,-1.1600)--(2.0833,-1.5000);
  \node at (2.2917,-1.3300) {$4$};
  \draw[densely dotted,black!55] (2.2917,-0.8400)--(2.2917,-1.1600);
  \draw (2.5000,-1.1600)--(2.5000,-1.5000);
  \node at (3.1250,-1.3300) {$5$};
  \draw[densely dotted,black!55] (3.1250,-0.4200)--(3.1250,-1.1600);
  \draw (3.7500,-1.1600)--(3.7500,-1.5000);
  \node at (4.3750,-1.3300) {$6$};
  \draw[densely dotted,black!55] (4.3750,-0.4200)--(4.3750,-1.1600);
  \draw (5.0000,-1.1600)--(5.0000,-1.5000);
  \node at (5.6250,-1.3300) {$7$};
  \draw[densely dotted,black!55] (5.6250,-0.4200)--(5.6250,-1.1600);
  \draw (6.2500,-1.1600)--(6.2500,-1.5000);
  \node at (6.8750,-1.3300) {$8$};
  \draw[densely dotted,black!55] (6.8750,-0.4200)--(6.8750,-1.1600);
  \node[below] at (0.0000,-1.5000) {$0$};
  \node[below] at (3.7500,-1.5000) {$1$};
  \node[below] at (7.5000,-1.5000) {$2$};
  \node[anchor=west] at (-0.0500,0.2200) {source forest ($P_-$)};
  \draw (1.8750,-2.3500)--(0.6250,-2.7700);
  \draw (1.8750,-2.3500)--(1.8750,-2.7700);
  \draw (1.8750,-2.3500)--(3.1250,-2.7700);
  \draw (0.6250,-2.7700)--(0.2083,-3.1900);
  \draw (0.6250,-2.7700)--(0.6250,-3.1900);
  \draw (0.6250,-2.7700)--(1.0417,-3.1900);
  \draw (5.6250,-2.3500)--(4.3750,-2.7700);
  \draw (5.6250,-2.3500)--(5.6250,-2.7700);
  \draw (5.6250,-2.3500)--(6.8750,-2.7700);
  \fill (1.8750,-2.3500) circle (1.3pt);
  \fill (0.6250,-2.7700) circle (1.3pt);
  \fill (0.2083,-3.1900) circle (1.3pt);
  \fill (0.6250,-3.1900) circle (1.3pt);
  \fill (1.0417,-3.1900) circle (1.3pt);
  \fill (1.8750,-2.7700) circle (1.3pt);
  \fill (3.1250,-2.7700) circle (1.3pt);
  \fill (5.6250,-2.3500) circle (1.3pt);
  \fill (4.3750,-2.7700) circle (1.3pt);
  \fill (5.6250,-2.7700) circle (1.3pt);
  \fill (6.8750,-2.7700) circle (1.3pt);
  \draw (0.0000,-3.5100) rectangle (7.5000,-3.8500);
  \node at (0.2083,-3.6800) {$1$};
  \draw[densely dotted,black!55] (0.2083,-3.1900)--(0.2083,-3.5100);
  \draw (0.4167,-3.5100)--(0.4167,-3.8500);
  \node at (0.6250,-3.6800) {$2$};
  \draw[densely dotted,black!55] (0.6250,-3.1900)--(0.6250,-3.5100);
  \draw (0.8333,-3.5100)--(0.8333,-3.8500);
  \node at (1.0417,-3.6800) {$3$};
  \draw[densely dotted,black!55] (1.0417,-3.1900)--(1.0417,-3.5100);
  \draw (1.2500,-3.5100)--(1.2500,-3.8500);
  \node at (1.8750,-3.6800) {$4$};
  \draw[densely dotted,black!55] (1.8750,-2.7700)--(1.8750,-3.5100);
  \draw (2.5000,-3.5100)--(2.5000,-3.8500);
  \node at (3.1250,-3.6800) {$5$};
  \draw[densely dotted,black!55] (3.1250,-2.7700)--(3.1250,-3.5100);
  \draw (3.7500,-3.5100)--(3.7500,-3.8500);
  \node at (4.3750,-3.6800) {$6$};
  \draw[densely dotted,black!55] (4.3750,-2.7700)--(4.3750,-3.5100);
  \draw (5.0000,-3.5100)--(5.0000,-3.8500);
  \node at (5.6250,-3.6800) {$7$};
  \draw[densely dotted,black!55] (5.6250,-2.7700)--(5.6250,-3.5100);
  \draw (6.2500,-3.5100)--(6.2500,-3.8500);
  \node at (6.8750,-3.6800) {$8$};
  \draw[densely dotted,black!55] (6.8750,-2.7700)--(6.8750,-3.5100);
  \node[below] at (0.0000,-3.8500) {$0$};
  \node[below] at (3.7500,-3.8500) {$1$};
  \node[below] at (7.5000,-3.8500) {$2$};
  \node[anchor=west] at (-0.0500,-2.1300) {target forest ($P_+$)};
  \begin{scope}[shift={(8.4500,-3.8500)}]
    \draw[black!25] (0,0) grid[step=0.3556] (3.2000,3.2000);
    \draw (0,0) rectangle (3.2000,3.2000);
    \draw[line width=1.1pt] (0.0000,0.0000)--(1.0667,0.3556)--(1.7778,1.0667)--(2.1333,2.1333)--(3.2000,3.2000);
    \node[below=0pt,inner sep=1pt] at (0.5333,0) {$1$};
    \node[left=0pt,inner sep=1pt] at (0,0.1778) {$1$};
    \node[below=0pt,inner sep=1pt] at (1.2444,0) {$2$};
    \node[left=0pt,inner sep=1pt] at (0,0.5333) {$2$};
    \node[below=0pt,inner sep=1pt] at (1.6000,0) {$3$};
    \node[left=0pt,inner sep=1pt] at (0,0.8889) {$3$};
    \node[below=0pt,inner sep=1pt] at (1.9556,0) {$4$};
    \node[left=0pt,inner sep=1pt] at (0,1.6000) {$4$};
    \node[below=0pt,inner sep=1pt] at (2.6667,0) {$5$};
    \node[left=0pt,inner sep=1pt] at (0,2.6667) {$5$};
    \node[anchor=south west] at (0,3.2200) {$h_{\tau'}$ on $[0,1]$};
  \end{scope}
\end{tikzpicture}
\caption{The element $h_{\tau'}$ of \cref{fig:characteristic} as a cyclic forest pair, $p=4$. Left: the source and target forests; each node is a standard interval, drawn above its midpoint, and under each forest is its forest partition of $[0,2]$, to scale. Matched leaves have the same number. The non-leaves are the intervals of faces $1$, $2$, $4$ in the source forest and of faces $1$, $2$, $3$ in the target forest, numbered as on the left of \cref{fig:characteristic}. These faces form polygons $P_-$ and $P_+$ as in \cref{prop:branch} for $h_{\tau'}$; $P_+$ is the shaded hexagon together with face~$2$. Right: the graph of $h_{\tau'}$ on $[0,1]$, on a grid of mesh $1/9$, with the matched intervals numbered on the axes; its slopes are $1/3$, $1$, $3$, $1$. On $[1,2]$, $h_{\tau'}$ is the identity.}
\label{fig:forest-pair}
\end{figure}

\paragraph{Polygons and forests.} The two faces of $\tau_{\mathrm{cyc}}$ with side $e_{\mathrm{cyc}}$ are $F_{[0,1]}$ and $F_{[1,2]}$. Let $P$ be the polygon formed by a finite connected set $\mathcal F$ of faces containing both. The arcs of the sides of $P$ form a forest partition of positive level, whose forest has as non-leaves the intervals $I$ with $F_I\in\mathcal F$: this holds for the two faces with side $e_{\mathrm{cyc}}$, and adding a face $F_I$ across a side of $P$ over $I$, as in the induction of \cref{lem:tree-density}(c), replaces $I$ by its children. Conversely, every forest partition of positive level arises: take for $\mathcal F$ the faces $F_I$ of the non-leaves $I$ of its forest, a connected set, since it contains $F_{[0,1]}$ and $F_{[1,2]}$ and with each $F_I$ the face of the parent of $I$. With \cref{lem:affine}, this translates the data of \cref{prop:branch} for $\tau_{\mathrm{cyc}}$ into those of \cref{lem:PL-forests}: polygons containing the two faces with side $e_{\mathrm{cyc}}$ into forest partitions of positive level, and branch maps between their sides into increasing affine maps.
\Cref{fig:forest-pair} shows these data for the marked tessellation one flip away in \cref{fig:characteristic}.

\subsection{Theorem A}\label{sec:theorem-a}

We prove Theorem A by matching the description of $\Pt_p(\tau'_{\mathrm{cyc}})$ in \cref{prop:branch} with that of $T_{n,2}$ in \cref{lem:PL-forests}, through polygons and forest partitions. For $p=3$, as $x\mapsto x/2$ conjugates $T_{2,2}$ onto Thompson's group $T$ \cite[\S5]{cannon:1996}, it is Kontsevich's observation that the Ptolemy group is isomorphic to $T$, proved by Imbert by way of piecewise-projective maps \cite[\S0 and Théorème~2.3]{Imbert:1997} (see the end of \cref{sec:hecke}).

\begin{thm}[Theorem A]\label{thm:main}
Let $p\geq3$ and $n=p-1$.
\begin{enumerate}[font=\normalfont]
\item[(a)] $\Pt_p(\tau'_{\mathrm{cyc}})=T_{n,2}$, as groups of homeomorphisms of $\R/2\Z$.
\item[(b)] For every marked tessellation $\tau'_*$, $q_p\,\Pt_p(\tau'_*)\,q_p^{-1}=T_{n,2}$, where $q_p$ is the characteristic map from $\tau'_*$ to $\tau'_{\mathrm{cyc}}$. In particular, $\Pt_p\cong T_{p-1,2}$.
\end{enumerate}
\end{thm}

\begin{proof}
Both groups consist of homeomorphisms of $\R/2\Z$, so we prove (a) by two inclusions, translating polygons into forest partitions as above.

(a) Let $f\in\Pt_p(\tau'_{\mathrm{cyc}})$. By \cref{prop:branch}, there are polygons $P_-$ and $P_+$, formed by finite connected sets of faces containing the two faces with side $e_{\mathrm{cyc}}$, such that $f(V(P_-))=V(P_+)$ and, on the arc $I$ of each side $s$ of $P_-$, $f=\beta_{s,f\cdot s}$. The arcs of the sides of $P_-$ and $P_+$ form two forest partitions of positive level. The map $s\mapsto f\cdot s$ from the sides of $P_-$ onto those of $P_+$ preserves cyclic order, and $f$ maps the arc $I$ of $s$ affinely onto that of $f\cdot s$, by \cref{lem:affine}. So $f$ is defined by a cyclic forest pair, and $f\in T_{n,2}$ by \cref{lem:PL-forests}.

Conversely, let $f\in T_{n,2}$. By \cref{lem:PL-forests}, $f$ is defined by a cyclic forest pair whose forest partitions have positive level; let $P_-$ and $P_+$ be the corresponding polygons. Their vertices are the endpoints of the intervals, so $f(V(P_-))=V(P_+)$. On the arc $I$ of a side $s$ of $P_-$, $f$ is the increasing affine map onto the partner of $I$, which is the arc of $f\cdot s$; so $f=\beta_{s,f\cdot s}$ on $I$ by \cref{lem:affine}. By \cref{prop:branch}, $f\in\Pt_p(\tau'_{\mathrm{cyc}})$.

(b) By \cref{lem:cyclotomic}, $q_p\cdot\tau'_*=\tau'_{\mathrm{cyc}}$. So \cref{prop:subgroup} with $k=q_p$ gives $\Pt_p(\tau'_{\mathrm{cyc}})=q_p\,\Pt_p(\tau'_*)\,q_p^{-1}$, and (a) applies.
\end{proof}

By \cref{rem:penner}, (b) also identifies Penner's group of words of flips with $T_{p-1,2}$, through $[w]\mapsto q_p\circ h_w^{-1}\circ q_p^{-1}$.

\section{The regular tessellation and Theorem B}\label{sec:hecke}

We compute $\Pt_p(\tau'_{\mathrm{reg}})$ for the regular tessellation, whose oriented edges form one orbit of the Hecke group $H_p$. Its branch maps are therefore restrictions of elements of $H_p$ (\cref{lem:hecke-branch}), so \cref{prop:branch} identifies $\Pt_p(\tau'_{\mathrm{reg}})$ with the group $\PHecke_p$ of piecewise-$H_p$ homeomorphisms (\cref{thm:hecke}, Theorem B). With \cref{thm:main}, the characteristic map $q_p$ from $\tau'_{\mathrm{reg}}$ to $\tau'_{\mathrm{cyc}}$ conjugates $\PHecke_p$ onto $T_{p-1,2}$ (\cref{cor:hecke}), which gives a piecewise-projective model of $T_{p-1,2}$; on $[0,\infty]$ and after a change of variable, $q_p$ is Panti's generalisation of Minkowski's question-mark function (\cref{prop:panti}).

\paragraph{The regular tessellation.} We work in the upper half-plane $\mathbb H$, identified with $\disk$ by the Cayley transform $z\mapsto(z-\mathrm i)/(z+\mathrm i)$, and write points of $\sircle$ as points of $\R\cup\{\infty\}$; increasing order on $\R$ is anticlockwise order, and $[a,b]$ denotes the arc from $a$ to $b$ in this order. For $\tau_{\mathrm{cyc}}$ we keep the coordinate $\R/2\Z$ of \cref{sec:cyclotomic}. For $g\in\mathrm{PSL}_2(\R)$ and a geodesic $s$, $g\cdot s=g(s)$, as Möbius transformations preserve cyclic order and map geodesics to geodesics. Let
\[
    H_p=\langle S,U\rangle,\qquad
    S(z)=-\frac1z,\quad U(z)=z+\lambda_p,
    \quad\lambda_p=2\cos\frac{\pi}{p}.
\]
This is the Hecke group, a Fuchsian group by Hecke's theorem \cite[\S4]{kattan-2022}. The \defemph{regular tessellation} $\tau_{\mathrm{reg}}$ is the set of $H_p$-images of the geodesic $\{0,\infty\}$, with marked edge $e_{\mathrm{reg}}=\{0,\infty\}$, from $0$ to $\infty$; we write $\tau'_{\mathrm{reg}}=(\tau_{\mathrm{reg}},e_{\mathrm{reg}})$. It is Kattan and Singerman's universal $p$-gonal tessellation, and its faces are the $H_p$-images of the \defemph{principal face}, the ideal $p$-gon with vertices $(US)^k(\infty)$, $0\leq k<p$ \cite[\S6 and \S6.1]{kattan-2022}; so its vertices form the orbit $X_p=H_p\cdot\infty$. It is locally finite. Indeed, $\Delta=\{|\mathrm{Re}\,z|<\lambda_p/2,\ |z|>1\}$ is a fundamental domain for $H_p$ \cite[Figure~6]{kattan-2022}; as $\Delta$ is convex and $U$ and $S$ pair its sides, a compact set meets only finitely many images $g(\bar\Delta)$ \cite[Theorem~9.2.6]{beardon}. Each edge $g\cdot\{0,\infty\}$ is $g(\rho)\cup gS(\rho)$ for the ray $\rho=\{\mathrm iy:y\geq1\}\subset\bar\Delta$, so a compact set meets only finitely many edges, and $\tau_{\mathrm{reg}}$ is a tessellation. For $p=3$, $H_3=\mathrm{PSL}_2(\Z)$ and $\tau_{\mathrm{reg}}$ is the Farey tessellation.

\begin{lem}\label{lem:hecke-branch}
Let $s$, $t$, $I$ and $J$ be as in \cref{def:branch-map}, for $\tau=\tau_{\mathrm{reg}}$. Exactly one $g\in H_p$ maps $s$ to $t$ with orientations, and $\beta_{s,t}=g$ on $I$.
\end{lem}

\begin{proof}
Each oriented edge is the image of $e_{\mathrm{reg}}$ under some element of $H_p$, as $S$ reverses $e_{\mathrm{reg}}$; so some $g\in H_p$ maps $s$ to $t$. As $g$ permutes the edges, $g\cdot(\tau_{\mathrm{reg}},s)=(\tau_{\mathrm{reg}},t)$, so $g$ is the characteristic map from $(\tau_{\mathrm{reg}},s)$ to $(\tau_{\mathrm{reg}},t)$ and is unique, by \cref{prop:characteristic}(a); its restriction to $I$ is $\beta_{s,t}$.
\end{proof}

So $H_p$ acts simply transitively on the oriented edges, and the same argument shows that the elements of $\Homeo(\sircle)$ that preserve $\tau_{\mathrm{reg}}$ are exactly those of $H_p$. Kattan and Singerman prove the uniqueness of $g$, that only the identity of $H_p$ fixes $0$ and $\infty$, by a different argument \cite[Lemma~6.1 and Theorem~6.2]{kattan-2022}. For $p=3$, the branch map from $\{0,\infty\}$, with arc $[0,\infty]$, to $\{0,1\}$, with arc $[0,1]$, is $z\mapsto z/(z+1)$.

\begin{defn}\label{def:PH}
$\PHecke_p$ is the group of orientation-preserving homeomorphisms $f$ of $\R\cup\{\infty\}$ for which there is a partition of $\R\cup\{\infty\}$ into finitely many closed arcs with endpoints in $X_p$ such that, on each arc, $f$ agrees with an element of $H_p$.
\end{defn}

It is a group because $H_p$ preserves $X_p$. It is Greenberg's group of piecewise-$H_p$ homeomorphisms with breakpoints in $X_p$ \cite[\S1.1 and \S1.11]{greenberg-1992}; for $p=3$ it is the group $\mathrm{PPSL}(2,\Z)$ of \cref{sec:intro} \cite[pp.~301--302]{penner}.

\begin{thm}[Theorem B]\label{thm:hecke}
$\Pt_p(\tau'_{\mathrm{reg}})=\PHecke_p$.
\end{thm}

\begin{proof}
By \cref{lem:hecke-branch}, the branch maps in condition~(3) of \cref{prop:branch} are restrictions of elements of $H_p$.

Let $f\in\Pt_p(\tau'_{\mathrm{reg}})$. By \cref{prop:branch}, there are polygons $P_-$ and $P_+$ such that $f(V(P_-))=V(P_+)$ and $f=\beta_{s,f\cdot s}$ on the arc of each side $s$ of $P_-$. These arcs partition $\R\cup\{\infty\}$, their endpoints are in $V(P_-)\subseteq X_p$, and on each of them $f$ agrees with an element of $H_p$ by \cref{lem:hecke-branch}. So $f\in\PHecke_p$.

Conversely, let $f\in\PHecke_p$, and choose a polygon $P_-$ formed by a finite connected set of faces whose vertices include the endpoints of the arcs of a partition for $f$; it exists, as these endpoints are vertices of finitely many faces and the dual graph is a tree. The arc $I$ of a side $s$ of $P_-$ contains no other vertex of $P_-$, so it lies in one arc of the partition, and $f=g$ on $I$ for some $g\in H_p$. Then $f\cdot s=g\cdot s$ is an edge, and $f=\beta_{s,f\cdot s}$ on $I$ by \cref{lem:hecke-branch}. The polygon $P_+$ with vertices $f(V(P_-))$ has the sides $f\cdot s$, which are edges; so it is a polygon of $\tau_{\mathrm{reg}}$, formed by a finite connected set of faces by \cref{lem:tree-density}(c). By \cref{prop:branch}, $f\in\Pt_p(\tau'_{\mathrm{reg}})$.
\end{proof}

For $p=3$, Theorem B is Penner's Theorem~3 \cite[p.~302]{penner}, which he credits to Imbert and Kontsevich; see Imbert \cite[Théorème~2.3]{Imbert:1997}.

\begin{cor}\label{cor:hecke}
Let $q_p$ be the characteristic map from $\tau'_{\mathrm{reg}}$ to $\tau'_{\mathrm{cyc}}$. Then $q_p\,\PHecke_p\,q_p^{-1}=T_{p-1,2}$.
\end{cor}

\begin{proof}
Combine \cref{thm:main}(b), for the reference $\tau'_{\mathrm{reg}}$, with \cref{thm:hecke}.
\end{proof}

To identify $q_p$, shown for $p=4$ in \cref{fig:regular-cyclotomic}, we compare it with Panti's Minkowski functions for the Hecke groups \cite{PANTI202250}. In his notation (his $m$ is our $p$), let $L(x)=x/(\lambda_px+1)$, $R=L^{-1}S$, $A_j=SR^{-j}$, $B_j=LA_jL^{-1}$ and $C_j(x)=(x+j-1)/n$ for $1\leq j\leq n$ \cite[\S2]{PANTI202250}, and let $M_p\colon[0,\lambda_p^{-1}]\to[0,1]$ be his Minkowski function, an increasing homeomorphism with $M_p\circ B_j=C_j\circ M_p$ \cite[\S5 and Theorem~5.1(1)]{PANTI202250}. For $p=3$, $M_3$ is Minkowski's question-mark function~$\mathord{?}$~\cite[\S5]{PANTI202250}.

\begin{prop}\label{prop:panti}
On $[0,\infty]$,
\begin{equation}\label{eq:panti}
    q_p(x)=M_p\Bigl(\frac{x}{\lambda_px+1}\Bigr),
\end{equation}
where the argument at $\infty$ is $\lambda_p^{-1}$; and $q_p(S(x))=q_p(x)+1$ for all $x$, which gives $q_p$ on $[\infty,0]=S([0,\infty])$.
\end{prop}

\begin{proof}
Both $q_p$ and $M_p\circ L$ conjugate the maps $A_j$ on $[0,\infty]$ to the maps $C_j$ on $[0,1]$, and only one increasing homeomorphism does so. As $L=SU^{-1}S$ and $R=SU$, we have $A_j=(US)^{-j}S\in H_p$. As $k$ goes from $0$ to $p-1$, $(US)^k(\infty)$ decreases from $\infty$ to $0$, so the principal face is the root of the branch beyond $e_{\mathrm{reg}}$ on the side of $[0,\infty]$; and $A_j$ maps $e_{\mathrm{reg}}$, from $0$ to $\infty$, to its side from $(US)^{p-j}(\infty)$ to $(US)^{p-j-1}(\infty)$, the $j$th of its sides other than $e_{\mathrm{reg}}$ in anticlockwise order. As $A_j$ preserves $\tau_{\mathrm{reg}}$, $q_pA_jq_p^{-1}$ preserves $\tau_{\mathrm{cyc}}$; by \cref{lem:transport}, it maps $[0,1]$ onto the arc $[(j-1)/n,\,j/n]$ of the $j$th side of $F_{[0,1]}$ other than $e_{\mathrm{cyc}}$, and $(\tau_{\mathrm{cyc}})_{[0,1]}$ onto $(\tau_{\mathrm{cyc}})_{[(j-1)/n,\,j/n]}$. By \cref{lem:rigidity,lem:affine}, $q_pA_j=C_jq_p$ on $[0,\infty]$. Also $(M_pL)A_j=M_pB_jL=C_j(M_pL)$. So $\psi=M_pLq_p^{-1}$ is an increasing homeomorphism of $[0,1]$ that fixes $0$ and $1$ and commutes with every $C_j$; by induction on $k$ it fixes every point of $n^{-k}\Z\cap[0,1]$, so $\psi=\mathrm{id}$, which is \eqref{eq:panti}. Finally, $S$ reverses $e_{\mathrm{reg}}$, so $q_pSq_p^{-1}$ preserves $\tau_{\mathrm{cyc}}$ and reverses $e_{\mathrm{cyc}}$; by uniqueness in \cref{prop:characteristic}(a) it is the translation $x\mapsto x+1$ of $\R/2\Z$, which does both.
\end{proof}

For $p=3$, \eqref{eq:panti} reads $q_3(x)=\mathord{?}\bigl(x/(x+1)\bigr)$. The face of the Farey tessellation beyond the edge between Farey neighbours $a/b$ and $c/d$ adds their mediant $(a+c)/(b+d)$, and $F_I$ adds the midpoint of $I$; so $q_3$ maps the mediant of two Farey neighbours to the midpoint of the arc between their images. Imbert's bijection $\iota$ (his $i$) from $\mathbb Q\cup\{\infty\}$ onto the dyadic points of $\R/\Z$ maps $0$ and $\infty$ to $0$ and $1/2$, and mediants to midpoints \cite[p.~315]{Imbert:1997}; so $q_3=2\iota$. Hence, after conjugation by $x\mapsto x/2$, \cref{cor:hecke} is Imbert's Théorème~1.1 \cite[p.~314]{Imbert:1997}, the isomorphism of $\mathrm{PPSL}(2,\Z)$ with Thompson's group $T$, of which Imbert sketches the proof. Cannon, Floyd and Parry prove it as $T\cong\mathit{PIP}^+(S^1)$ for the circle $[0,1]/\{0\sim1\}$, by the argument for their Theorem~7.2 \cite[Theorem~7.3]{cannon:1996}.

\section{Concluding remarks}\label{sec:conclusion}

For tessellations by ideal $p$-gons, Theorem A answers the question of Osborne and Stiegemann recalled in \cref{sec:intro} \cite[\S7, pp.~34--35]{Osborne_2020}, and Theorem B realises the answer, $T_{p-1,2}$, as a group of piecewise-$H_p$ homeomorphisms. Their dynamics for holographic codes use unitary representations of $T$ and of the Ptolemy group \cite{Osborne_2020}; representations of the groups $T_{p-1,2}$, and holographic codes built on $p$-gonal tessellations together with their physical and error-correcting properties, are not treated here.

The argument rests on the dual tree (\cref{lem:tree-density}(a)): the characteristic map is built face by face along it (\cref{sec:characteristic}), and finite modifications correspond to pairs of forests (\cref{sec:T-forests}). Tessellations with vertices inside the disc have dual graphs with cycles, and the argument does not apply to them.

\section*{Tool use}

An initial version of this work, treating the case $p=4$, was prepared several years ago without artificial intelligence. For the present version we worked mainly with ChatGPT Astra (OpenAI), Claude Opus~5.5 and~5.6 (Anthropic) and Gemini Pro~3.1 (Google). We used them to generalise and simplify the results and their proofs, and to write the paper. We also used Claude to search the literature and check the citations against their sources, to write the scripts that draw the figures, and to write a program that checks the flip sequences of \cref{lem:cycle,lem:marked} for $3\leq p\leq31$. We have checked all proofs, and we take full responsibility for the content of the paper.

\begingroup
\interlinepenalty=10000
\bibliographystyle{plain}
\bibliography{lit}
\endgroup
\end{document}